\documentclass{compositio}
\usepackage{mathrsfs}
\usepackage{amsmath}
\usepackage{amssymb}
\usepackage{verbatim}
\usepackage{xcolor}
\usepackage{graphicx}
\usepackage{textcomp}
\usepackage[all]{xy}
\numberwithin{equation}{section}

\theoremstyle{plain}
\newtheorem{theorem}{Theorem}[section]
\newtheorem{question}{Question}[section]
\newtheorem{proposition}{Proposition}[section]
\newtheorem{corollary}{Corollary}[section]
\newtheorem{lemma}{Lemma}[section]

\theoremstyle{definition}
\newtheorem{definition}{Definition}[section]

\theoremstyle{remark}

\newtheorem{problem}{Problem}[section]

\begin{document}

\title{On Twisted Constants of the Form-Type Calabi-Yau Equation II}

\author{Hongjie Wang}
\email{wanghongjie@fudan.edu.cn}

\classification{32Q15, 53C55}
\keywords{balanced metric, form-type Calabi-Yau equation}

\begin{abstract}
    Assume that $X$ is a compact balanced manifold of complex dimension of at least $3$. We discuss the regularity of the solution space of the form-type Calabi-Yau equation on $X$ when $X$ admits a smooth sub-astheno-K\"ahler metric. Motivated by the fact above, we introduce the notion of extremal form-type Calabi-Yau metric by regarding the twisted constant as a functional on the solution space based on the first part of the series. And we prove the non-existence of non-K\"ahler extremal form-type Calabi-Yau metric. As a byproduct of the proof, we find the Euler-Lagrange equation of extremal form-type Calabi-Yau metrics in the sense above. Moreover, the variation of the solution spaces is shortly discussed.
\end{abstract}

\maketitle

\section{Introduction}\label{Sect-intro}

Assume that $(X^{n},\omega_{0})$ is a compact balanced manifold, such that 
\[
n:=\dim_{\mathbb{C}}X\geqslant 3.
\] 
And we fix a volume form $\mu\in C^{\infty}(X,\Lambda^{n,n}_{\mathbb{R}})$. For $\varphi\in C^{\infty}(X,\Lambda^{n-2,n-2}_{\mathbb{R}})$(or $C^{r+2,\alpha}(X,\Lambda^{n-2,n-2}_{\mathbb{R}})$ for some $r\in \mathbb{N}$ and $\alpha\in(0,1)$), we call 
\[
\left\{
\begin{aligned}
	&\omega^{n-1}_{\varphi}=\omega^{n-1}_{0}+i\partial\overline{\partial}\varphi>0,\\
	&\omega^{n}_{\varphi}=C(\varphi)\mu,\quad \exists\, C(\varphi)\in \mathbb{R}_{>0}
\end{aligned}
\right.
\]
the form-type Calabi-Yau equation. As $\omega^{n-1}_{\varphi}$ is smooth and positive, there exists a unique smooth balanced metric $\omega_{\varphi}$, such that 
\[
\omega^{n-1}_{\varphi}=(\omega_{\varphi})^{n-1}
\]
by the discussion in \cite{Mic82}. And the notation above is justified. In the following of the paper, we denote 
\[
\omega^{k}_{\varphi}=(\omega_{\varphi})^{k}
\]
whenever $\omega^{n-1}_{\varphi}$ is a positive $(n-1,n-1)$-form for every positive integer $k$. We call the constants in the form-type Calabi-Yau equation the twisted constants of the equation, and denote them by $C(\varphi)$ (as the solution $\varphi$ to the equation is not unique in general, even modulo $\ker \partial\overline{\partial}$), and $\mu$ is a fixed smooth volume form on $X$. Then for $r\in \mathbb{N}$ and a fixed $\alpha\in(0,1)$, we denote 
\[
\begin{aligned}
	&\mathcal{P}_{r+2}([\omega^{n-1}_{0}]_{\text{BC}}):=\{\varphi\in C^{r+2,\alpha}(X,\Lambda^{n-2,n-2}_{\mathbb{R}})\mid \omega^{n-1}_{\varphi}=\omega^{n-1}_{0}+i\partial\overline{\partial}\varphi>0\},\\
	&\mathcal{S}_{r+2}([\omega^{n-1}_{0}]_{\text{BC}},\mu):=\{\varphi\in\mathcal{P}_{r+2}([\omega^{n-1}_{0}]_{\text{BC}})\mid \omega^{n}_{\varphi}=C(\varphi)\mu \text{\, for some $C(\varphi)\in \mathbb{R}_{>0}$}\}.
\end{aligned}
\]
The definitions given above are different from those given in the first part of the series. However, they only differ by the quotient with respect to $\ker \partial\overline{\partial} \cap C^{r+2,\alpha}(X,\Lambda^{n-2,n-2}_{\mathbb{R}})$, respectively. So we hope the reader need not be too concerned about these differences. By the result of George in \cite[Theorem 1.2]{Geo25}, we know that in the case when $X$ admits a smooth sub-astheno-K\"ahler metric $\omega_{-}$, i.e., 
\[
i\partial\overline{\partial}\omega^{n-2}_{-}\leqslant 0,
\]
the solution space $\mathcal{S}_{r+2}([\omega^{n-1}_{0}]_{\text{BC}},\mu)$ is always non-empty. And we obtain that $\mathcal{S}_{r+2}([\omega^{n-1}_{0}]_{\text{BC}},\mu)$ is a $C^{1}$-Banach-Finsler manifold when $r\geqslant n+6$. 
\begin{theorem}\label{thm-intr-smoothness-S}
	Assume that $r\geqslant n+6$ is an integer and that $X^{n}$ admits a smooth sub-astheno-K\"ahler metric $\omega_{-}$, i.e., 
	\[
	i\partial\overline{\partial}\omega^{n-2}_{-}\leqslant 0.
	\]
	Then the solution space $\mathcal{S}_{r+2}([\omega^{n-1}_{0}]_{\text{BC}},\mu)$ is a deformation retract $C^{1}$-submanifold of the Banach-Finsler space $\mathcal{P}_{r+2}([\omega^{n-1}_{0}]_{\text{BC}})$. Moreover, $\mathcal{S}_{r+2}([\omega^{n-1}_{0}]_{\text{BC}},\mu)$ is contractible.
\end{theorem}

Then according to our proof of Theorem \ref{thm-intr-smoothness-S}, we immediately obtain the following corollary.

\begin{corollary}\label{cor-intro-S-C1-frechet-and-contractible}
	Under the setting above, 
	\[
	\mathcal{S}([\omega^{n-1}_{0}]_{\text{BC}},\mu):=\lim_{r\rightarrow +\infty}{\mathcal{S}_{r+2}([\omega^{n-1}_{0}]_{\text{BC}},\mu)}
	\]
	is a deformation retract $C^{1}$-submanifold of the non-linear Fr\'echet space
	\[
	\mathcal{P}([\omega^{n-1}_{0}]_{\text{BC}}):=\lim_{r\rightarrow +\infty}{\mathcal{P}_{r+2}([\omega^{n-1}_{0}]_{\text{BC}})}
	\] 
	by the induced topology.
\end{corollary}

With these facts in mind, we are convinced that the twisted constant $C(\varphi)$ varies as $\varphi$ varies in $\mathcal{S}_{r+2}([\omega^{n-1}_{0}]_{\text{BC}},\mu)$. It is natural to guess that we might be able to find a canonical balanced metric implied by the following theorem from \cite[Theorem 2]{FWW10}.

\begin{theorem}[\cite{FWW10}]\label{thm-FWW10}
	Assume that $X$ is an $n$-dimensional compact K\"ahler manifold, and that there exists an everywhere nonvanishing holomorphic $n$-form $\Omega$ on $X$. Let $\omega_{0}$ be a Calabi-Yau metric on $X$, such that $\|\Omega\|_{\omega_{0}}=1$. If there is a balanced metric $\omega$ on $X$, such that $[\omega^{n-1}]=[\omega^{n-1}_{0}]\in H^{n-1,n-1}_{\text{BC}}(X,\mathbb{R})$ and $\|\Omega\|_{\omega}=C\leqslant 1$, we can obtain that $C=1$ and that 
	\[
	\omega=\omega_{0}.
	\]
\end{theorem}

By virtue of the results above, as well as the notion of a H\"older distribution defined by Mi\v{s}ur and Palle in \cite{MP19} as elements in the dual Banach space
\[
C^{r,\alpha}(X,\Lambda^{n,n}_{\mathbb{R}})^{\ast},
\]
we deduce the following result by the application of the Lagrange multiplier method.

\begin{theorem}\label{thm-intr-criterial-eq}
	Assume that $(X,\omega_{0})$ is an $n$-dimensional compact balanced manifold, $r\in[n+6,+\infty)\cap \mathbb{N}$ and $\alpha\in (0,1)$. Assume moreover that $X$ admits a smooth sub-astheno-K\"ahler metric. If $\omega_{\varphi_{0}}$ corresponds to $\varphi_{0}\in\mathcal{S}_{r+2}([\omega^{n-1}_{0}]_{\text{BC}},\mu)$ which extremizes the twisted constant, there will be a weak solution $\lambda_{0}\in C^{r,\alpha}(X,\Lambda^{n,n}_{\mathbb{R}})^{\ast}$ to equation 
	\[
	i\partial\overline{\partial}[(1+\lambda_{0}-\overline{\lambda}^{\varphi_{0}}_{0})\omega_{\varphi_{0}}]=0.
	\]
	Here 
	\[
	\overline{\lambda}^{\varphi_{0}}_{0}:=\frac{\langle\lambda_{0},\omega^{n}_{\varphi_{0}}\rangle}{\int_{X}{\omega^{n}_{\varphi_{0}}}}.
	\] 
	And $\langle-,-\rangle$ denotes the standard pairing of dual spaces.
\end{theorem}

For convenience, we will call the metric $\omega_{\varphi}$ with respect to $\varphi\in\mathcal{S}_{r+2}([\omega^{n-1}_{0}]_{\text{BC}},\mu)$ which maximizes or minimizes $C(\varphi)$ the extremal form-type Calabi-Yau metric. And the equation in Theorem \ref{thm-intr-criterial-eq} will be called the Euler-Lagrange equation of extremal form-type Calabi-Yau metrics with respect to $\omega_{\varphi_{0}}$. The first author pointed out that the results of the semilinear equation in \cite{FWW13} can serve well in the study of the Euler-Lagrange equation above. Following the idea above, we derive the following theorem by the results in \cite{FWW13}.

\begin{theorem}\label{thm-intr-main-thm}
	Assume that $(X,\omega_{0})$ is a compact balanced manifold with a smooth sub-astheno-K\"ahler metric $\omega_{-}$, i.e., 
	\[
	i\partial\overline{\partial}\omega^{n-2}_{-}\leqslant 0.
	\]
	And let $r\in\mathbb{Z}\cap[n+6,\infty)$. Then $\omega_{\varphi_{0}}$ is an extremal form-type Calabi-Yau metric if and only if $\omega_{\varphi_{0}}$ is a K\"ahler form-type Calabi-Yau metric. In particular, if $X$ admits an extremal form-type Calabi-Yau metric $\omega_{\varphi}$, $X$ must be a K\"ahler manifold and $[\omega^{n-1}_{0}]_{\text{BC}}\in\mathbf{b}(\mathcal{K}(X))$. Here 
	\[
	\begin{aligned}
		\mathbf{b}:\mathcal{K}(X)&\longrightarrow\mathcal{B}(X)\\
		[\omega]_{\text{BC}}&\mapsto [\omega^{n-1}]_{\text{BC}}
	\end{aligned}
	\] 
	is the balanced map introduced in \cite{FX14}. And 
	\[
	\mathcal{K}(X):=\{[\omega]_{\text{BC}}\in H^{1,1}_{\text{BC}}(X,\mathbb{R})\mid \text{$\omega$ is a K\"ahler metric form on $X$}\}
	\]
	is the K\"ahler cone of $X$.
\end{theorem}

We remark that Theorem \ref{thm-intr-main-thm} implies the Theorem 1.3 in the first part of our series. Notice that according to the construction of Latorre and Ugarte in \cite{LU17}, and that of Fino, Grantcharov and Vezzoni in \cite{FGV19}, there exist plenty of non-K\"ahler balanced manifolds which admit astheno-K\"ahler metrics (which are naturally sub-astheno-K\"ahler metrics). Therefore, the assumptions made above are not too restrictive. However, according to the results above, no non-K\"ahler extremal form-type Calabi-Yau metric is found yet. Nonetheless we still hope that the regularity of $\mathcal{S}_{r+2}([\omega^{n-1}_{0}]_{\text{BC}},\mu)$ can be helpful to the search of canonical non-K\"ahler metrics, maybe in terms of some more natural functionals rather than the volume functional( twisted constant) considered by us. 

Besides, we re-obtain the following result proved by Ivanov and Papadopoulos in \cite[Lemma 3.7]{IP13} in the discussion of the $k$-Gauduchon metrics as a partial generalization of \cite[Corollary 15, Theorem 16]{FWW13}.

\begin{theorem}\label{thm-intr-sigma-1-balance=1}
	Assume that $X$ is an $n$-dimensional compact balanced manifold( $n\geqslant 3$) with a balanced metric $\omega$ which is not K\"ahler. And we fix $k\in[1,n-2]\cap \mathbb{N}$. Then there exists a $v\in C^{\infty}(X,\mathbb{R})$ unique up to a constant, such that 
	\[
	i\partial\overline{\partial}(e^{v}\omega^{k})\wedge\omega^{n-k-1}=\gamma_{k}e^{v}\omega^{n}.
	\] 
	Here $\gamma_{k}\in \mathbb{R}_{>0}$. 
\end{theorem}

The organization of the paper is given below. In Section \ref{Sect-setting}, we give the basic setting in the paper. And Section \ref{Sect-regularity-of-S} is devoted to the proof of the regularity of $\mathcal{S}_{r+2}([\omega^{n-1}_{0}]_{\text{BC}},\mu)$. Then we make further discussion of $\mathcal{S}_{r+2}([\omega^{n-1}_{0}]_{\text{BC}},\mu)$ and deduce the proof of a split submersion theorem (Theorem \ref{thm-p-is-fiber-bundle}) in Section \ref{Sect-var-solution-space}. Next, we give the weak explicit upper bound of the twisted constant in Section \ref{Sect-twi-const} which would be of use in the following sections. In order to prepare for the proof of Theorem \ref{thm-intr-main-thm}, we recall the semilinear equations introduced in \cite{FWW13}, and give the proof of Theorem \ref{thm-intr-sigma-1-balance=1} as well as the introduction of the paired $k$-Gauduchon equations in Section \ref{Sect-k-Gaud-eq}. In Section \ref{Sect-Crit-Eq}, we give the proof of Theorem \ref{thm-intr-criterial-eq} and Theorem \ref{thm-intr-main-thm}. As the final part, Section \ref{Sect-remark} consists of some remarks and some further questions to consider in the study of the form-type Calabi-Yau equation.

\section{Setting}\label{Sect-setting}
Let $(X, \omega_{0})$ be an $n$-dimensional compact balanced manifold. For convenience, we will always normalize the smooth volume form $\mu$ in the rest of the paper in the sense that 
\[
\int_{X}{\mu}=1.
\] 
For $\varphi\in C^{\infty}(X,\Lambda^{n-2,n-2}_{\mathbb{R}})$, we call
\begin{equation}\label{eq-ft-CY}
	\left\{
	\begin{aligned}
		&\omega^{n-1}_{\varphi}=\omega^{n-1}_{0}+i\partial\overline{\partial}\varphi>0,\\
		&\omega^{n}_{\varphi}=C(\varphi)\mu
	\end{aligned}
	\right.
\end{equation}
the form-type Calabi-Yau equation, where $C(\varphi)$ is a positive constant. Here we always denote the real vector bundle over $X$ defined by sections of smooth real $(l,l)$-forms on $X$ by
\[
\Lambda^{l,l}_{\mathbb{R}}:=\Lambda^{l,l}_{\mathbb{R}}T^{\ast}X.
\]
If $\varphi$ is a solution to equation (\ref{eq-ft-CY}), we will call the metric $\omega_{\varphi}$ the form-type Calabi-Yau metric. In the rest of the paper, we always assume that there is a smooth sub-astheno-K\"ahler metric $\omega_{-}$ on $X$, i.e., 
\[
i\partial\overline{\partial}\omega^{n-2}_{-}\leqslant 0.
\]
For a positive integer $r$ to be determined and we fix an $\alpha\in(0,1)$, we denote
\[
\begin{aligned}
	\mathcal{P}_{r+2}([\omega^{n-1}_{0}]_{\text{BC}})&:=\{\varphi\in C^{r+2,\alpha}(X,\Lambda^{n-2,n-2}_{\mathbb{R}})\mid \omega^{n-1}_{\varphi}=\omega^{n-1}_{0}+i\partial\overline{\partial}\varphi>0\},\\
	\mathcal{S}_{r+2}([\omega^{n-1}_{0}]_{\text{BC}},\mu)&:=\{\varphi\in\mathcal{P}_{r+2}([\omega^{n-1}_{0}]_{\text{BC}})\mid \text{$\varphi$ is a solution to equation (\ref{eq-ft-CY})}\},
\end{aligned}
\]
as well as 
\[
\begin{aligned}
	&\overline{\mathcal{P}}_{r}([\omega^{n-1}_{0}]_{\text{BC}}):=\{\omega^{n-1}_{\varphi}\mid \varphi\in\mathcal{P}_{r+2}([\omega^{n-1}_{0}]_{\text{BC}})\},\\
	&\overline{\mathcal{S}}_{r}([\omega^{n-1}_{0}]_{\text{BC}},\mu):=\{\omega^{n-1}_{\varphi}\mid \varphi\in\mathcal{S}_{r+2}([\omega^{n-1}_{0}]_{\text{BC}},\mu)\}.
\end{aligned}
\]
We can see that $\mathcal{P}_{r+2}([\omega^{n-1}_{0}]_{\text{BC}})$ and $\overline{\mathcal{P}}_{r}([\omega^{n-1}_{0}]_{\text{BC}})$ are open domains in the Banach spaces
\[
C^{r+2,\alpha}(X,\Lambda^{n-2,n-2}_{\mathbb{R}}) \text{ and }C^{r,\alpha}(X,\Lambda^{n-1,n-1}_{\mathbb{R}}),
\]
respectively (the latter is due to the closedness of $\ker \partial\overline{\partial}$ in $C^{r+2,\alpha}(X,\Lambda^{n-2,n-2}_{\mathbb{R}})$). Thus we notice that they are (incomplete) $C^{1}$-Banach-Finsler manifolds with metrics induced by the Banach spaces above respectively. 
According to \cite{Geo25}, $\mathcal{S}_{r+2}([\omega^{n-1}_{0}]_{\text{BC}},\mu)$ and $\overline{\mathcal{S}}_{r}([\omega^{n-1}_{0}]_{\text{BC}},\mu)$ are always non-empty by virtue of the existence of $\omega_{-}$. Moreover, we find that $\mathcal{P}_{r+2}([\omega^{n-1}_{0}]_{\text{BC}})$ and $\mathcal{S}_{r+2}([\omega^{n-1}_{0}]_{\text{BC}},\mu)$ are vector bundles over $\overline{\mathcal{P}}_{r}([\omega^{n-1}_{0}]_{\text{BC}})$ and $\overline{\mathcal{S}}_{r}([\omega^{n-1}_{0}]_{\text{BC}},\mu)$ with the same fiber  
\[
K=\{\varphi\in C^{r+2,\alpha}(X,\Lambda^{n-2,n-2}_{\mathbb{R}})\mid i\partial\overline{\partial} \varphi=0\}.
\]
We also see that $\mathcal{P}_{r+2}([\omega^{n-1}_{0}]_{\text{BC}})$ and $\overline{\mathcal{P}}_{r}([\omega^{n-1}_{0}]_{\text{BC}})$ are contractible $C^{1}$-Banach-Finsler manifolds due to their convexity in the Banach spaces above. Thus it is clear that $\mathcal{P}_{r+2}([\omega^{n-1}_{0}]_{\text{BC}})$ and $\mathcal{S}_{r+2}([\omega^{n-1}_{0}]_{\text{BC}},\mu)$ are trivial vector bundles over $\overline{\mathcal{P}}_{r}([\omega^{n-1}_{0}]_{\text{BC}})$ and $\overline{\mathcal{S}}_{r}([\omega^{n-1}_{0}]_{\text{BC}},\mu)$, respectively. In order to justify the manifold structure of the vector bundle $\mathcal{S}_{r+2}([\omega^{n-1}_{0}]_{\text{BC}},\mu)$ over $\overline{\mathcal{S}}_{r}([\omega^{n-1}_{0}]_{\text{BC}},\mu)$, we will prove the smoothness of $\mathcal{S}_{r+2}([\omega^{n-1}_{0}]_{\text{BC}},\mu)$ and $\overline{\mathcal{S}}_{r}([\omega^{n-1}_{0}]_{\text{BC}},\mu)$ in the next section.

\section{Smoothness of $\mathcal{S}_{r+2}([\omega^{n-1}_{0}]_{\text{BC}},\mu)$}\label{Sect-regularity-of-S}\label{Sect-smooth-of-solution-space}

To begin with, we define the characterizing operator of the form-type Calabi-Yau equation (\ref{eq-ft-CY}). We denote  
\[
\begin{aligned}
	&\mathcal{E}^{r,\alpha}(X,\Lambda^{n,n}_{\mathbb{R}})=\{\Phi\in C^{r,\alpha}(X,\Lambda^{n,n}_{\mathbb{R}})\mid \int_{X}{\Phi}=0\},\\
	&\mathcal{E}^{r,\alpha}(X,\mathbb{R})=\{f\in C^{\infty}(X,\mathbb{R})\mid \int_{X}{f\mu}=0\},
\end{aligned}
\]
where $r$ is a positive integer to be determined and $\alpha\in (0,1)$. 

\begin{definition}\label{def-def-operator-of-fy-CY}
	Under the setting above, we denote 
	\[
	\begin{aligned}
		G:\mathcal{P}_{r+2}([\omega^{n-1}_{0}]_{\text{BC}})&\longrightarrow\mathcal{E}^{r,\alpha}(X,\Lambda^{n,n}_{\mathbb{R}})\\
		\varphi&\mapsto \omega^{n}_{\varphi}-(\int_{X}{\omega^{n}_{\varphi}})\mu.
	\end{aligned}
	\]
	And we call $G$ the characterizing operator of equation (\ref{eq-ft-CY}).
\end{definition}

We can see that 
\[
G^{-1}(0)=\mathcal{S}_{r+2}([\omega^{n-1}_{0}]_{\text{BC}},\mu)
\]
without much difficulty.
This observation justifies the naming of $G$.

Now we will prove the following lemma.
\begin{lemma}\label{lem-G-submersion}
	Assume that $r\geqslant n+6$ and that $X$ admits a smooth sub-astheno-K\"ahler metric $\omega_{-}$, i.e., 
	\[
	i\partial\overline{\partial}\omega^{n-2}_{-}\leqslant 0.
	\] 
	Then for any $\varphi_{0}\in G^{-1}(0)=\mathcal{S}_{r+2}([\omega^{n-1}_{0}]_{\text{BC}},\mu)$, $\ker DG_{\varphi_{0}}$ is a split subspace of $C^{r+2,\alpha}(X,\Lambda^{n-2,n-2}_{\mathbb{R}})$.
\end{lemma}

\begin{proof}
	$\text{Step}\, 1$, We first deal with the case in which $X$ admits an smooth astheno-K\"ahler metric $\omega_{a}$, i.e.,
	\[
	i\partial\overline{\partial}\omega^{n-2}_{a}=0.
	\]
	We notice that the characterizing operator $G$ is a smooth operator. For $\varphi_{0}\in \mathcal{S}_{r+2}([\omega^{n-1}_{0}]_{\text{BC}},\mu)$, we derive the Fr\'echet derivative of $G$ at $\varphi_{0}$ as follows.
	\[
	\begin{aligned}
		DG_{\varphi_{0}}(\phi)&:=\lim_{t\rightarrow 0}\frac{1}{t}\{(\omega^{n}_{\varphi_{0}+t\phi}-\omega^{n}_{\varphi_{0}})-[\int_{X}{(\omega^{n}_{\varphi_{0}+t\phi}-\omega^{n}_{\varphi_{0}})}]\mu\}\\
		&=nD(\omega_{\varphi})_{\varphi_{0}}(\phi)\wedge\omega^{n-1}_{\varphi_{0}}-n(\int_{X}{D(\omega_{\varphi})_{\varphi_{0}}(\phi)\wedge \omega^{n-1}_{\varphi_{0}}})\mu\\
		&=\frac{n}{n-1}\{D(\omega^{n-1}_{\varphi})_{\varphi_{0}}(\phi)\wedge \omega_{\varphi_{0}}-[\int_{X}{D(\omega^{n-1}_{\varphi})_{\varphi_{0}}(\phi)\wedge \omega_{\varphi_{0}}}]\mu\}\\
		&=\frac{n}{n-1}[i\partial\overline{\partial}\phi\wedge\omega_{\varphi_{0}}-(\int_{X}{i\partial\overline{\partial}\phi\wedge \omega_{\varphi_{0}}})\mu]\\
		&=\frac{n}{n-1}(i\partial\overline{\partial}\phi\wedge \omega_{\varphi_{0}}-\frac{\int_{X}{i\partial\overline{\partial}\phi\wedge\omega_{\varphi_{0}}}}{\int_{X}{\omega^{n}_{\varphi_{0}}}}\omega^{n}_{\varphi_{0}}).
	\end{aligned}
	\]
	The last equality follows from the fact that $\varphi_{0}\in \mathcal{S}_{r+2}([\omega^{n-1}_{0}]_{\text{BC}},\mu)$. And we obtain that for $\varphi_{0}\in G^{-1}(0)$, 
	\[
	\begin{aligned}
		DG_{\varphi_{0}}:C^{r+2,\alpha}(X,\Lambda^{n-2,n-2}_{\mathbb{R}})&\longrightarrow \mathcal{E}^{r,\alpha}(X,\Lambda^{n,n}_{\mathbb{R}})\\
		\phi\mapsto \frac{n}{n-1}&(i\partial\overline{\partial}\phi\wedge \omega_{\varphi_{0}}-\frac{\int_{X}{i\partial\overline{\partial}\phi\wedge\omega_{\varphi_{0}}}}{\int_{X}{\omega^{n}_{\varphi_{0}}}}\omega^{n}_{\varphi_{0}}).
	\end{aligned}
	\]
	Now we define the operator
	\[
	\begin{aligned}
		L_{\varphi_{0}}:C^{r+2,\alpha}(X,\mathbb{R})&\longrightarrow \mathcal{E}^{r,\alpha}(X,\Lambda^{n,n}_{\mathbb{R}})\\
		f\mapsto  i\partial\overline{\partial}&(f\omega^{n-2}_{a})\wedge \omega_{\varphi_{0}}-\frac{\int_{X}{i\partial\overline{\partial}(f\omega^{n-2}_{a})\wedge \omega_{\varphi_{0}}}}{\int_{X}{\omega^{n}_{\varphi_{0}}}}\omega^{n}_{\varphi_{0}}.
	\end{aligned}
	\]
	Here $\omega_{a}$ is a smooth astheno-K\"ahler metric of $X$. By the technique developed in \cite[Section 3]{FWW10}, we are able to obtain the surjectivity of $L_{\varphi_{0}}$ when $r\geqslant n+4$. This fact is pointed out by John Loftin according to \cite{FWW15}. Whence we obtain a short exact sequence of Banach spaces.
	\begin{equation}\label{eq-restr-ses}
		0\rightarrow\ker L_{\varphi_{0}}\hookrightarrow C^{r+2,\alpha}(X,\mathbb{R})\overset{L_{\varphi_{0}}}{\longrightarrow}\mathcal{E}^{r,\alpha}(X,\Lambda^{n,n}_{\mathbb{R}})\rightarrow 0
	\end{equation}
	As $L_{\varphi_{0}}$ is the sum of a linear elliptic differential operator of second order which satisfies the maximum principle( thus a Fredholm operator), i.e.,
	\[
	\begin{aligned}
		C^{r+2,\alpha}(X,\mathbb{R})&\longrightarrow C^{r,\alpha}(X,\Lambda^{n,n}_{\mathbb{R}})\\
		f&\mapsto i\partial\overline{\partial}(f\omega^{n-2}_{a})\wedge\omega_{\varphi_{0}}
	\end{aligned}
	\]
	and a bounded linear operator of rank at most $1$, i.e.,
	\[
	\begin{aligned}
		C^{r+2,\alpha}(X,\mathbb{R})&\longrightarrow C^{r,\alpha}(X,\Lambda^{n,n}_{\mathbb{R}})\\
		f&\mapsto -\frac{\int_{X}{i\partial\overline{\partial}(f\omega^{n-2}_{a})\wedge\omega_{\varphi_{0}}}}{\int_{X}{\omega^{n}_{\varphi_{0}}}}\omega^{n}_{\varphi_{0}},
	\end{aligned}
	\]
	it must be a Fredholm operator between $C^{r+2,\alpha}(X,\mathbb{R})$ and $C^{r,\alpha}(X,\Lambda^{n,n}_{\mathbb{R}})$ as a result of the stability of Fredholm operator under the perturbation of a bounded linear operator of finite rank. Fortunately, we notice that $\mathcal{E}^{r,\alpha}(X,\Lambda^{n,n}_{\mathbb{R}})$ is a hyperplane of $C^{r,\alpha}(X,\Lambda^{n,n}_{\mathbb{R}})$, which is equal to the kernel of the bounded linear functional
	\[
	\begin{aligned}
		C^{r,\alpha}(X,\Lambda^{n,n}_{\mathbb{R}})&\longrightarrow \mathbb{R}\\
		\Phi&\mapsto \int_{X}{\Phi}.
	\end{aligned}
	\]
	Combining the discussions above, we see that $L_{\varphi_{0}}$ is a Fredholm operator between $C^{r+2,\alpha}(X,\mathbb{R})$ and $C^{r,\alpha}(X,\Lambda^{n,n}_{\mathbb{R}})$. As 
	\[
	\text{Im \,}L_{\varphi_{0}}=\mathcal{E}^{r,\alpha}(X,\Lambda^{n,n}_{\mathbb{R}}),
	\] 
	we see that $L_{\varphi_{0}}$ is a surjective Fredholm operator from $C^{r+2,\alpha}(X,\mathbb{R})$ to $\mathcal{E}^{r,\alpha}(X,\Lambda^{n,n}_{\mathbb{R}})$. In particular, we have
	\[
	\dim_{\mathbb{R}} \ker L_{\varphi_{0}}<\infty.
	\]
	Therefore, the short exact sequence (\ref{eq-restr-ses}) of Banach spaces splits by the finiteness of $\dim_{\mathbb{R}} \ker L_{\varphi_{0}}$. Moreover, we notice that 
	\[
	DG_{\varphi_{0}}(f\omega^{n-2}_{a})=\frac{n}{n-1}L_{\varphi_{0}}(f).
	\]
	Hence we obtain the following split short exact sequence of Banach spaces for every $\varphi_{0}\in G^{-1}(0)$ when $r\geqslant n+4$.
	\[
	0\rightarrow \ker DG_{\varphi_{0}}\hookrightarrow C^{r+2,\alpha}(X,\Lambda^{n-2,n-2}_{\mathbb{R}})\overset{DG_{\varphi_{0}}}{\longrightarrow} \mathcal{E}^{r,\alpha}(X,\Lambda^{n,n}_{\mathbb{R}})\rightarrow 0.
	\]
	This implies that $\ker DG_{\varphi_{0}}$ is a split subspace of $C^{r+2,\alpha}(X,\Lambda^{n-2,n-2}_{\mathbb{R}})$.
	
	$\text{Step}\, 2$, For the general case, the non-emptiness of $\mathcal{S}_{r+2}([\omega^{n-1}_{0}]_{\text{BC}},\mu)$ is ensured by \cite[Theorem 1.2]{Geo25}. In a similar fashion, the Fr\'echet derivative of $G$ at $\varphi_{0}\in\mathcal{S}_{r+2}([\omega^{n-1}_{0}]_{\text{BC}},\mu)$ is also 
	\[
	DG_{\varphi_{0}}(\phi)=\frac{n}{n-1}(i\partial\overline{\partial}\phi\wedge\omega_{\varphi_{0}}-\frac{\int_{X}{i\partial\overline{\partial}\phi\wedge\omega_{\varphi_{0}}}}{\int_{X}{\omega^{n}_{\varphi_{0}}}}\omega^{n}_{\varphi_{0}}).
	\]
	And we can replace $\omega_{a}$ by $\omega_{-}$ in the construction of the intermediate operator $L_{\varphi_{0}}$, i.e., we denote
	\[ 
	\begin{aligned}
		L'_{\varphi_{0}}:C^{r+2,\alpha}(X,&\mathbb{R})\longrightarrow \mathcal{E}^{r,\alpha}(X,\Lambda^{n,n}_{\mathbb{R}})\\
		f&\mapsto i\partial\overline{\partial}(f\omega^{n-2}_{-})\wedge \omega_{\varphi_{0}}-\frac{\int_{X}{i\partial\overline{\partial}(f\omega^{n-2}_{-})\wedge\omega_{\varphi_{0}}}}{\int_{X}{\omega^{n}_{\varphi_{0}}}}\omega^{n}_{\varphi_{0}}.
	\end{aligned} 
	\]
	By the technique developed in \cite[Section 3]{FWW10}, the main part of the new $L'_{\varphi_{0}}$ is also a Fredholm operator of index $0$ as a result of the validity of the maximum principle in $\omega_{-}$ case. And similarly, we decompose $L'_{\varphi_{0}}$ into the sum of a linear elliptic differential operator of second order which satisfies the maximum principle by the property of $\omega_{-}$, i.e., the main part 
	\[
	\begin{aligned}
		C^{r+2,\alpha}(X&,\mathbb{R})\longrightarrow C^{r,\alpha}(X,\Lambda^{n,n}_{\mathbb{R}})\\
		f&\mapsto i\partial\overline{\partial}(f\omega^{n-2}_{-})\wedge \omega_{\varphi_{0}}
	\end{aligned}
	\]
	and a bounded linear operator of rank at most $1$, i.e., 
	\[
	\begin{aligned}
		C^{r+2,\alpha}(X&,\mathbb{R})\longrightarrow C^{r,\alpha}(X,\Lambda^{n,n}_{\mathbb{R}})\\
		f&\mapsto -\frac{\int_{X}{i\partial\overline{\partial}(f\omega^{n-2}_{-})\wedge\omega_{\varphi_{0}}}}{\int_{X}{\omega^{n}_{\varphi_{0}}}}\omega^{n}_{\varphi_{0}}.
	\end{aligned}
	\]
	Thus it must be a Fredholm operator between $C^{r+2,\alpha}(X,\mathbb{R})$ and $C^{r,\alpha}(X,\Lambda^{n,n}_{\mathbb{R}})$. The surjectivity of $L'_{\varphi_{0}}$ follows from the elliptic regularity as above. And the same observation in Step 1 also applies here, i.e., the fact that $\mathcal{E}^{r,\alpha}(X,\Lambda^{n,n}_{\mathbb{R}})$ is a hyperplane of $C^{r,\alpha}(X,\Lambda^{n,n}_{\mathbb{R}})$. Thus $L'_{\varphi_{0}}$ is a surjective Fredholm operator from $C^{r+2,\alpha}(X,\mathbb{R})$ to $\mathcal{E}^{r,\alpha}(X,\Lambda^{n,n}_{\mathbb{R}})$. In particular, we have 
	\[
	\dim_{\mathbb{R}}\,\ker L'_{\varphi_{0}}<\infty.
	\]
	Therefore, the splitness of $DG_{\varphi_{0}}$ can be obtained in a similar fashion to that in Step 1. To determine the kernel, we moreover require that $r\geqslant n+6$ in this case in view of the last claim in Section \ref{Sect-k-Gaud-eq}.
	
	Hence the proof is complete.
\end{proof}

We remark that the proof of Lemma \ref{lem-G-submersion} is independent of the fact that $\omega_{0}$ is a balanced metric. And the non-emptiness of $\mathcal{S}_{r+2}([\omega^{n-1}_{0}]_{\text{BC}},\mu)$ is proved when $\omega_{0}$ is a Gauduchon metric by Sz\'ekelyhidi, Tosatti and Weinkove in \cite{STW17}. Thus we pose the following question.

\begin{question}\label{ques-form-type-for-hermitian}
	Assume that $(X,\omega_{0})$ is an $n$-dimensional compact Hermitian manifold, $\mu\in C^{\infty}(X,\Lambda^{n,n}_{\mathbb{R}})$ is a normalized volume form and that $X$ admits a smooth sub-astheno-K\"ahler metric $\omega_{-}$. Does the equation 
	\[
	\left\{
	\begin{aligned}
		\omega^{n-1}_{\varphi}&=\omega^{n-1}_{0}+i\partial\overline{\partial}\varphi,\\
		\omega^{n}_{\varphi}&=C(\varphi)\mu
	\end{aligned}
	\right.
	\]
	admit a smooth solution? Here $C(\varphi)\in\mathbb{R}_{>0}$.
\end{question} 

Now we recall the following proposition in differential geometry(cf. \cite[Chapter 2, Proposition 2.2]{Lan01}).

\begin{proposition}\label{prop-criterion-submersion}
	Let $X$, $Y$ be Banach-Finsler manifolds of class $C^{p}(p\geqslant 1)$. Let $f:X\rightarrow Y$ be a $C^{p}$-morphism. Let $x\in X$. Then $f$ is a split submersion at $x$ if and only if there exists a chart $(U,\psi_{1})$ at $x$ and $(V,\psi_{2})$ at $f(x)$ such that $D(\psi_{2}\circ f\circ\psi^{-1}_{1})_{\psi_{1}(x)}$ is surjective and its kernel splits.
\end{proposition} 

By virtue of Lemma \ref{lem-G-submersion} and Proposition \ref{prop-criterion-submersion}, we obtain the smoothness of $\mathcal{S}_{r+2}([\omega^{n-1}_{0}]_{\text{BC}},\mu)$ and $\overline{\mathcal{S}}_{r}([\omega^{n-1}_{0}]_{\text{BC}},\mu)$.
\begin{theorem}\label{thm-smoothness-of-S}
	Under the setting above, if $X$ admits a smooth sub-astheno-K\"ahler metric $\omega_{-}$, i.e., 
	\[
	i\partial\overline{\partial}\omega^{n-2}_{-}\leqslant 0,
	\] 
	the solution space $\mathcal{S}_{r+2}([\omega^{n-1}_{0}]_{\text{BC}},\mu)$ must be a $C^{1}$-submanifold of the Banach-Finsler space $\mathcal{P}_{r+2}([\omega^{n-1}_{0}]_{\text{BC}})$. Meanwhile, $\overline{\mathcal{S}}_{r}([\omega^{n-1}_{0}]_{\text{BC}},\mu)$ will be a $C^{1}$-submanifold of the Banach-Finsler space $\overline{\mathcal{P}}_{r}([\omega^{n-1}_{0}]_{\text{BC}})$.
\end{theorem}

We mention that the regularity of $\overline{\mathcal{S}}_{r}([\omega^{n-1}_{0}]_{\text{BC}},\mu)$ can be deduced from the splitting of the short exact sequence of Banach spaces in the proof of Lemma \ref*{lem-G-submersion}.

In the last part of the section. We give a detailed proof of the second part of Theorem \ref{thm-intr-smoothness-S}.

\begin{definition}\label{def-correction-operator-Ra-R-}
	Under the setting above, we assume that $\omega_{a}$ is a smooth astheno-K\"ahler metric on $X$ and that $\omega_{-}$ a smooth sub-astheno-K\"ahler metric( which is not astheno-K\"ahler) on $X$. Then we denote by 
	\[
	\begin{aligned}
		R_{a}:\mathcal{P}_{r+2}([\omega^{n-1}_{0}]_{\text{BC}})&\longrightarrow \mathcal{S}_{r+2}([\omega^{n-1}_{0}]_{\text{BC}},\mu)\\
		\varphi&\mapsto \varphi+f_{a}\omega^{n-2}_{a}.\\
		R_{-}:\mathcal{P}_{r+2}([\omega^{n-1}_{0}]_{\text{BC}})&\longrightarrow \mathcal{S}_{r+2}([\omega^{n-1}_{0}]_{\text{BC}},\mu)\\
		\varphi&\mapsto \varphi+f_{-}\omega^{n-2}_{-}.
	\end{aligned}
	\] 
	Here $f_{a}$ and $f_{-}$ are determined by 
	\[
	\left\{
	\begin{aligned}
		&\omega^{n}_{\varphi+f_{a}\omega^{n-2}_{a}}=C(\varphi+f_{a}\omega^{n-2}_{a})\mu,\quad \text{and}\quad\int_{X}{f_{a}\mu}=0,\\
		&\omega^{n}_{\varphi+f_{-}\omega^{n-2}_{-}}=C(\varphi+f_{-}\omega^{n-2}_{-})\mu,\quad 
		\text{and }\int_{X}{f_{-}\mu}=0,
	\end{aligned}
	\right.
	\]
	where $C(\varphi+f_{a}\omega^{n-2}_{a})$ and $C(\varphi+f_{-}\omega^{n-2}_{-})$ are positive constants determined uniquely. And we moreover denote 
	\[
	\begin{aligned}
		C_{a}:\mathcal{P}_{r+2}([\omega^{n-1}_{0}]_{\text{BC}})&\longrightarrow \mathbb{R}\\
		\varphi&\mapsto C(\varphi+f_{a}\omega^{n-2}_{a})\\
		C_{-}:\mathcal{P}_{r+2}([\omega^{n-1}_{0}]_{\text{BC}})&\longrightarrow \mathbb{R}\\
		\varphi&\mapsto C(\varphi+f_{-}\omega^{n-2}_{-}).    
	\end{aligned}
	\] 
	The normalized uniqueness and existence of $f_{a}$ and the uniqueness and existence of $f_{-}$ are ensured by the result of George in \cite{Geo25}, while the regularity of $f_{a}$ and $f_{-}$ is an immediate consequence of the technique of parabolic flow developed in \cite{STW17}, the $C^{0}$-estimate by \cite{Geo25}, as well as the standard Schauder theory of elliptic partial differential equations, which we refer the readers to \cite{Evan10,GT01}.
\end{definition}

We remark that 
\[
C_{a}(\varphi)=C_{a}(R_{a}(\varphi))=\frac{\int_{X}\omega^{n}_{R_{a}(\varphi)}}{\int_{X}{\mu}},\quad \text{and \quad} C_{-}(\varphi)=C_{-}(R_{-}(\varphi))=\frac{\int_{X}\omega^{n}_{R_{-}(\varphi)}}{\int_{X}{\mu}}
\]
for every $\varphi\in\mathcal{P}_{r+2}([\omega^{n-1}_{0}]_{\text{BC}})$. Thus for every $\varphi\in\mathcal{P}_{r+2}([\omega^{n-1}_{0}]_{\text{BC}})$, $C_{a}(\varphi)$ and $C_{-}(\varphi)$ depends $C^{1}$-continuously on $R_{a}(\varphi)$ and $R_{-}(\varphi)$, respectively. In a similar fashion, $R_{a}(\varphi)$ and $R_{-}(\varphi)$ depends $C^{1}$-continuously on $f$ and $f'$, respectively.

\begin{theorem}\label{thm-continuity-of-R-wrt-Theta-0}
	Under the setting above, the normalized $f_{a}$ and $f_{-}$ in Definition \ref{def-correction-operator-Ra-R-} are continuous with respect to $\varphi$. In particular, $R_{a}$ and $R_{-}$, and thus $C_{a}$ and $C_{-}$ are continuous with respect to $\varphi\in\mathcal{P}_{r+2}([\omega^{n-1}_{0}]_{\text{BC}})$ with respect to the topology induced by the $C^{r+2,\alpha}$-norm.
\end{theorem}

We remark that a K\"ahler metric is automatically an astheno-K\"ahler metric. Thus the corresponding continuity of the correction operator defined with respect to a K\"ahler metric in the $C^{r+2,\alpha}$-norm is implied by Theorem \ref{thm-continuity-of-R-wrt-Theta-0}. Thus we are going to fulfill one of our promises in the first part of the series here.

\begin{proof}[Proof of Theorem \ref{thm-continuity-of-R-wrt-Theta-0}]
	$\text{Case}\, 1$, In the case of $R_{a}$, we consider the following operator 
	\[
	\begin{aligned}
		H_{a}:\mathcal{E}^{r+2,\alpha}(X,\mathbb{R})&\times \mathcal{P}_{r+2}([\omega^{n-1}_{0}]_{\text{BC}})\longrightarrow \mathcal{E}^{r,\alpha}(X,\Lambda^{n,n}_{\mathbb{R}})\\
		(g&,\varphi)\mapsto \omega^{n}_{\varphi+g\omega^{n-2}_{a}}-\frac{\int_{X}{\omega^{n}_{\varphi+g\omega^{n-2}_{a}}}}{\int_{X}{\mu}}\mu.
	\end{aligned}
	\]
	It is clear that if $\varphi\in\mathcal{P}_{r+2}([\omega^{n-1}_{0}]_{\text{BC}})$, 
	\[
	R_{a}(\varphi)=\varphi+f_{a}\omega^{n-2}_{a}
	\]
	if and only if 
	\[
	H_{a}(f_{a},\varphi)=0.
	\]
	For every $(f_{a},\varphi)\in H^{-1}_{a}(\{0\})$, we calculate the Fr\'echet derivative of $H_{a}$ at $(f_{a},\varphi)$ in the direction of the first component. 
	\[
	\begin{aligned}
		DH_{a,(f_{a},\varphi)}(\tilde{f},0):=&\lim_{t\rightarrow 0}\frac{1}{t}\bigl\{(\omega^{n}_{\varphi+(f_{a}+t\tilde{f})\omega^{n-2}_{a}}-\omega^{n}_{\varphi+f_{a}\omega^{n-2}_{a}})\\
		&-\big[\frac{\int_{X}{(\omega^{n}_{\varphi+(f_{a}+t\tilde{f})\omega^{n-2}_{a}}-\omega^{n}_{\varphi+f_{a}\omega^{n-2}_{a}})}}{\int_{X}{\mu}}\big]\mu\bigr\}\\
		=&\frac{n}{n-1}\big[i\partial\overline{\partial}(\tilde{f}\omega^{n-2}_{a})\wedge \omega_{\varphi+f_{a}\omega^{n-2}_{a}}-\frac{\int_{X}{i\partial\overline{\partial}(\tilde{f}\omega^{n-2}_{a})\wedge\omega_{\varphi+f_{a}\omega^{n-2}_{a}}}}{\int_{X}{\mu}}\mu\big].
	\end{aligned}
	\]
	As $(f_{a},\varphi)\in H^{-1}_{a}(\{0\})$, we see that $\varphi+f_{a}\omega^{n-2}_{a}\in \mathcal{S}_{r+2}([\omega^{n-1}_{0}]_{\text{BC}},\mu)$. And 
	\[
	\frac{1}{\int_{X}{\mu}}\mu=\frac{1}{\int_{X}{\omega^{n}_{\varphi+f_{a}\omega^{n-2}_{a}}}}\omega^{n}_{\varphi+f_{a}\omega^{n-2}_{a}}.
	\] 
	Then it is clear that the surjectivity and the splitness of the bounded linear operator 
	\[
	DH_{a,(f_{a},\varphi)}:\mathcal{E}^{r+2,\alpha}(X,\mathbb{R})\times \{0\}\longrightarrow \mathcal{E}^{r,\alpha}(X,\Lambda^{n,n}_{\mathbb{R}})
	\]
	is equivalent to that of $L_{\varphi+f_{a}\omega^{n-2}_{a}}$ in the first step of the proof of Lemma \ref{lem-G-submersion}. And a similar discussion to that proof, as well as the application of Proposition \ref*{prop-criterion-submersion}, shows that $H^{-1}_{a}(\{0\})$ is a $C^{1}$-submanifold of the Banach-Finsler space $\mathcal{E}^{r+2,\alpha}(X,\mathbb{R})\times \mathcal{P}_{r+2}([\omega^{n-1}_{0}]_{\text{BC}})$. Hence the continuity of $f$, thus those of $R_{a}$ and $C_{a}$, with respect to $\varphi\in\mathcal{P}_{r+2}([\omega^{n-1}_{0}]_{\text{BC}})$ is obtained in the case of $R_{a}$ as a result of the remark before Theorem \ref{thm-continuity-of-R-wrt-Theta-0}.	
	
	$\text{Case}\, 2$, In the case of $R_{-}$, we consider the following operator 
	\[
	\begin{aligned}
		H_{-}:\mathcal{E}^{r+2,\alpha}(X,\mathbb{R})&\times \mathcal{P}_{r+2}([\omega^{n-1}_{0}]_{\text{BC}})\longrightarrow \mathcal{E}^{r,\alpha}(X,\Lambda^{n,n}_{\mathbb{R}})\\
		(g&,\varphi)\mapsto \omega^{n}_{\varphi+g\omega^{n-2}_{-}}-\frac{\int_{X}{\omega^{n}_{\varphi+g\omega^{n-2}_{-}}}}{\int_{X}{\mu}}\mu.
	\end{aligned}
	\]
	Similarly, for $\varphi\in\mathcal{P}_{r+2}([\omega^{n-1}_{0}]_{\text{BC}})$,
	\[
	R_{-}(\varphi)=\varphi+f_{-}\omega^{n-2}_{-}
	\]
	if and only if 
	\[
	H_{-}(f_{-},\varphi)=0.
	\]
	For every $(f_{-},\varphi)\in H^{-1}_{-}(\{0\})$, we calculate the Fr\'echet derivative of $H_{-}$ in the direction of the first component. In a similar fashion, we obtain 
	\[
	DH_{-,(f_{-},\varphi)}(\tilde{f},0)=\frac{n}{n-1}\big[i\partial\overline{\partial}(\tilde{f}\omega^{n-2}_{-})\wedge\omega_{\varphi+f_{-}\omega^{n-2}_{-}}-\frac{\int_{X}{i\partial\overline{\partial}(\tilde{f}\omega^{n-2}_{-})\wedge\omega_{\varphi+f_{-}\omega^{n-2}_{-}}}}{\int_{X}{\mu}}\mu\big].
	\]
	As $\varphi+f_{-}\omega^{n-2}_{-}=R_{-}(\varphi)\in\mathcal{S}_{r+2}([\omega^{n-1}_{0}]_{\text{BC}},\mu)$, we see that 
	\[
	\frac{1}{\int_{X}{\mu}}\mu=\frac{1}{\int_{X}{\omega^{n}_{\varphi+f_{-}\omega^{n-2}_{-}}}}\omega^{n}_{\varphi+f_{-}\omega^{n-2}_{-}}.
	\]
	And the surjectivity and splitness of $DH_{a,(f_{-},\varphi)}$ is equivalent to that of $L'_{\varphi+f_{-}\omega^{n-2}_{-}}$ in the second step of the proof of Lemma \ref{lem-G-submersion}. By the arbitrariness of $(f_{-},\varphi)\in H^{-1}_{-}(\{0\})$, as well as Proposition \ref{prop-criterion-submersion}, we see that $H^{-1}_{-}(\{0\})$ is a submanifold of the Banach-Finsler space $C^{r+2,\alpha}(X,\mathbb{R})\times \mathcal{P}_{r+2}([\omega^{n-1}_{0}]_{\text{BC}})$. In particular, $f_{-}$, thus also $R_{-}$ and $C_{-}$, is continuous with respect to $\varphi\in\mathcal{P}_{r+2}([\omega^{n-1}_{0}]_{\text{BC}})$.
	
	Hence the proof is complete.
\end{proof}

We remark that similar $C^{1}$-continuity of the twisted constants of Monge-Amp\`ere type with respect to the initial data can be obtained in a similar way( by the implicit function theorem).

Then in a similar fashion to that in the first part of the series, we can obtain the second part of Theorem \ref{thm-intr-smoothness-S}. 

\begin{theorem}\label{thm-contractible-S-deformation-retract-of-P}
	Under the setting above, $\mathcal{S}_{r+2}([\omega^{n-1}_{0}]_{\text{BC}},\mu)$ is the deformation retract of $\mathcal{P}_{r+2}([\omega^{n-1}_{0}]_{\text{BC}})$. Moreover, $\mathcal{S}_{r+2}([\omega^{n-1}_{0}]_{\text{BC}},\mu)$ is contractible for every $r\in[n+6,+\infty)\cap\mathbb{N}$. 
\end{theorem}

\section{Variation of Solution Spaces}\label{Sect-var-solution-space}

Firstly, we fix $r\in [n+6,+\infty)\cap\mathbb{N}$ and $\alpha\in (0,1)$ as before. Fix a universal smooth family 
\[
UBF:=\{\omega_{\xi'}\}_{\xi'\in\mathcal{B}(X)}
\] 
of smooth balanced metrics, such that 
\[
\omega^{n-1}_{\xi'}\in\xi'.
\] 
Here the smoothness of the family $UBF$ is in the sense that we fix a Euclidean metric on $H^{n-1,n-1}_{\text{BC}}(X,\mathbb{R})$, and the functional 
\[
\begin{aligned}
	\mathcal{B}(X)&\longrightarrow C^{\infty}(X,\Lambda^{1,1}_{\mathbb{R}})\\
	\xi'&\mapsto \omega_{\xi'}
\end{aligned}
\]
is smooth with respect to the norms of the two metric spaces. Moreover, we require that it has a local smooth inverse at every $\xi'\in\mathcal{B}(X)$. Denote  
\[
\begin{aligned}
	\mathcal{P}^{tot}_{r+2}(X)&=\{(\xi',\varphi)\mid \text{$\xi'\in\mathcal{B}(X)$ and $\varphi\in\mathcal{P}_{r+2}([\omega^{n-1}_{\xi'}]_{\text{BC}})$}\},\\
	\overline{\mathcal{P}}^{tot}_{r}(X)&=\{\omega^{n-1}\mid \text{there exists a $\xi'\in\mathcal{B}(X)$, so that $\omega^{n-1}\in \overline{\mathcal{P}}_{r}([\omega^{n-1}_{\xi'}]_{\text{BC}})$}\}.
\end{aligned}
\]
Here $\omega_{\xi'}$ is determined by the fixed family $UBF$ before. And by virtue of the convexity of $\overline{\mathcal{P}}^{tot}_{r}(X)$, we notice that the trivial vector bundle with fiber 
\[
K=\{\psi\in C^{r+2,\alpha}(X,\Lambda^{n-2,n-2}_{\mathbb{R}})\mid i\partial\overline{\partial}\psi=0\}
\] 
over $\overline{\mathcal{P}}^{tot}_{r}(X)$, i.e., 
\[
\overline{\mathcal{P}}^{tot}_{r}(X)\times K,
\]
is diffeomorphic to $\mathcal{P}^{tot}_{r+2}(X)$. Because of this fact, we will identify $\mathcal{P}^{tot}_{r+2}(X)$ with $\overline{\mathcal{P}}^{tot}_{r}(X)\times K$ below. We remark that $\psi$, $\psi'$, $\psi_{1}$ and $\psi_{2}$ are always assumed to be elements of $K$ in the rest of the section. Now we recall that the balanced cone of $X$ is 
\[
\mathcal{B}(X):=\{[\omega^{n-1}]\in H^{n-1,n-1}_{\mathrm{BC}}(X,\mathbb{R})\mid \text{$\omega$ is a balanced metric on $X$}\}
\]
(cf. \cite{FX14}). Then we naturally notice two split submersions over $\mathcal{B}(X)$ in the following.
\[
\begin{aligned}
	\overline{\pi}:\overline{\mathcal{P}}^{tot}_{r}(X)&\longrightarrow \mathcal{B}(X)\\
	\omega^{n-1}&\mapsto [\omega^{n-1}]_{\text{BC}},\\
	\pi:\mathcal{P}^{tot}_{r+2}(X)&\longrightarrow \mathcal{B}(X)\\
	(\omega^{n-1},\psi)&\mapsto [\omega^{n-1}]_{\text{BC}}.
\end{aligned}
\]
We remark that the smoothness of $\overline{\pi}$ and $\pi$ is implied by our choices of $UBF$. We conjecture that $\overline{\mathcal{P}}^{tot}_{r}(X)$ and $\mathcal{P}^{tot}_{r+2}(X)$ are fiber bundles over $\mathcal{B}(X)$ with fiber $\overline{\mathcal{P}}_{r}([\omega^{n-1}_{0}]_{\text{BC}})$ and $\mathcal{P}_{r+2}([\omega^{n-1}_{0}]_{\text{BC}})$ at $[\omega^{n-1}_{0}]\in \mathcal{B}(X)$, respectively, though it is not easy to prove or disprove to our knowledge. If the answer is positive, the fiber bundle structures of $\overline{\mathcal{P}}^{tot}_{r}$ and $\mathcal{P}^{tot}_{r+2}(X)$ might be derived from the convexity of $\overline{\mathcal{P}}^{tot}_{r}(X)$, $\mathcal{P}^{tot}_{r+2}(X)$ and $\mathcal{B}(X)$.

Following a similar fashion to that in Section \ref{Sect-regularity-of-S}, we define the operator 
\[
\begin{aligned}
	G^{tot}:\mathcal{P}^{tot}_{r+2}(X)(\cong \overline{\mathcal{P}}^{tot}_{r}(X)\times K)&\longrightarrow \mathcal{E}^{r,\alpha}(X,\Lambda^{n,n}_{\mathbb{R}})\\
	(\omega^{n-1},\psi)&\mapsto \omega^{n}-(\int_{X}{\omega^{n}})\mu.
\end{aligned}
\]
Here $\mu$ is a fixed smooth volume form on $X$, and $\mu$ is normalized so that 
\[
\int_{X}{\mu}=1.
\]
For the convenience of later discussion, we now derive the Fr\'echet derivative of $G^{tot}$ at $(\omega^{n-1}_{1},\psi_{1})\in\mathcal{P}^{tot}_{r+2}(X)$.

\begin{equation}\label{eq-der-of-G^tot}
	\begin{aligned}
		DG^{tot}_{(\omega^{n-1}_{1},\psi_{1})}(\xi,\psi)&=\lim_{t\rightarrow 0}{\frac{1}{t}[(\omega^{n-1}_{1}+t\xi+ti\partial\overline{\partial}\psi)^{\frac{n}{n-1}}-\big(\int_{X}{(\omega^{n-1}_{1}+t\xi+ti\partial\overline{\partial}\psi)^{\frac{n}{n-1}}}\big)\mu]}\\
		&=\frac{n}{n-1}[\omega_{1}\wedge \xi-\big(\int_{X}{\omega_{1}\wedge\xi}\big)\mu],\qquad \forall (\xi,\psi)\in T_{(\omega^{n-1}_{1},\psi_{1})}\mathcal{P}^{tot}_{r+2}(X).
	\end{aligned}
\end{equation}

Then we have the following lemma.
\begin{lemma}\label{lem-G^tot-submer}
	For any $z=(\omega^{n-1},\psi)\in (G^{tot})^{-1}(0)$, $\ker DG^{tot}_{z}$ is a split subspace of
	\[
	T_{z}\mathcal{P}^{tot}_{r+2}(X)=C^{r+2,\alpha}(X,\Lambda^{n-2,n-2}_{\mathbb{R}})\times H^{n-1,n-1}_{\text{BC}}(X,\mathbb{R}).
	\]
\end{lemma}

\begin{proof}
	By virtue of Lemma \ref{lem-G-submersion}, for any $z=(\omega^{n-1},\psi)\in (G^{tot})^{-1}(0)$, the following short exact sequence of Banach spaces splits. 
	\[
	0\rightarrow \ker DG^{tot}_{z}|_{\pi^{-1}([\omega^{n-1}]_{\text{BC}})}\hookrightarrow C^{r+2,\alpha}(X,\Lambda^{n-2,n-2}_{\mathbb{R}})\overset{DG^{tot}_{z}|_{\pi^{-1}([\omega^{n-1}]_{\text{BC}})}}{\longrightarrow} \mathcal{E}^{r,\alpha}(X,\Lambda^{n,n}_{\mathbb{R}})\rightarrow 0.
	\]
	As a result of the splitting of 
	\[
	(DG^{tot}_{z})|_{C^{r+2,\alpha}(X,\Lambda^{n-2,n-2}_{\mathbb{R}})\times\{0\}}=DG^{tot}_{z}|_{\pi^{-1}([\omega^{n-1}]_{\text{BC}})},
	\]
	as well as a similar argument to that in the proof of Lemma \ref{lem-G-submersion},  the following short exact sequence of Banach spaces also splits.
	\[
	0\rightarrow \ker DG^{tot}_{z}\hookrightarrow C^{r+2,\alpha}(X,\Lambda^{n-2,n-2}_{\mathbb{R}})\times H^{n-1,n-1}_{\mathrm{BC}}(X,\mathbb{R})\overset{DG^{tot}_{z}}{\longrightarrow} \mathcal{E}^{r,\alpha}(X,\Lambda^{n,n}_{\mathbb{R}})\rightarrow 0.
	\]
	Whence $\ker DG^{tot}_{z}$ is a split subspace of $C^{r+2,\alpha}(X,\Lambda^{n-2,n-2}_{\mathbb{R}})\times H^{n-1,n-1}_{\text{BC}}(X,\mathbb{R})$.
\end{proof}

Then the smoothness of $(G^{tot})^{-1}(0)$ can be obtained as a result of Lemma \ref{lem-G^tot-submer} and Proposition \ref{prop-criterion-submersion}.

\begin{corollary}
	Under the setting above, $(G^{tot})^{-1}(0)$ is a $C^{1}$-submanifold of the Banach-Finsler space $\mathcal{P}^{tot}_{r+2}(X)$.
\end{corollary}

We denote $(G^{tot})^{-1}(0)$ by $\mathcal{S}^{tot}_{r+2}(X,\mu)$. And we call $\mathcal{S}^{tot}_{r+2}(X,\mu)$ the total solution space of class $C^{r+2,\alpha}$ of the form-type Calabi-Yau equation
\[
\left\{
\begin{aligned}
	&\omega \text{ is a balanced metric of $X$,}\\
	&\omega^{n}=C_{\omega}\mu.
\end{aligned}
\right.
\]
Here $C_{\omega}$ is a positive constant. 

In a similar fashion to that in the Introduction, we obtain the following corollary.

\begin{corollary}
	Under the setting above, 
	\[
	\mathcal{S}^{tot}(X,\mu):=\lim_{r\rightarrow +\infty}{\mathcal{S}^{tot}_{r+2}(X,\mu)}
	\]
	is a deformation retract $C^{1}$-submanifold of the nonlinear Fr\'echet space 
	\[
	\mathcal{P}^{tot}_{\infty}(X):=\lim_{r\rightarrow +\infty}{\mathcal{P}^{tot}_{r+2}(X)}.
	\]
	Moreover, it is a contractible subspace.
\end{corollary}

Moreover, it is clear that 
\[
\begin{aligned}
	p=\pi|_{\mathcal{S}^{tot}_{r+2}(X,\mu)}: \mathcal{S}^{tot}_{r+2}(X,\mu)&\longrightarrow \mathcal{B}(X)\\
	(\omega^{n-1},\psi)&\mapsto [\omega^{n-1}]
\end{aligned}
\]
is surjective by virtue of the non-emptiness of $\mathcal{S}_{r+2}([\omega^{n-1}]_{\text{BC}},\mu)$ for every $[\omega^{n-1}]_{\text{BC}}\in \mathcal{B}(X)$. And we give the following lemma.

\begin{lemma}\label{lem-p:S^tot->B-is-submersion}
	Under the setting above, we assume that $[\omega^{n-1}]_{\text{BC}}\in \mathcal{B}(X)$. Then for any $z\in p^{-1}([\omega^{n-1}]_{\text{BC}})$, $p$ is a split submersion at $z$.
\end{lemma}

\begin{proof}
	As we have mentioned above, the surjectivity of $p$ is clear by our setting of $UBF$. Now we try to prove the surjectivity and the splitness of its derivative. Precisely speaking, we are going to show that for every $(\omega^{n-1},\psi)\in\mathcal{S}^{tot}_{r+2}(X,\mu)$, $Dp_{(\omega^{n-1},\psi)}$ is surjective and $\ker Dp_{(\omega^{n-1},\psi)}$ is a split subspace of $T_{(\omega^{n-1},\psi)}\mathcal{S}^{tot}_{r+2}(X,\mu)$. 
	Now we assume that $(\omega^{n-1},\psi)\in\mathcal{S}^{tot}_{r+2}(X,\mu)\subset \mathcal{P}^{tot}_{r+2}(X)$. 
	
	For the surjective part, we notice that for every $[\xi]\in H^{n-1,n-1}_{\text{BC}}(X,\mathbb{R})$, there exists a smooth $\xi'\in[\xi]$. We are going to prove that there exists a $\phi\in C^{r+2,\alpha}(X,\Lambda^{n-2,n-2})$, so that 
	\[
	DG^{tot}_{(\omega^{n-1},\psi)}(i\partial\overline{\partial}\phi+\xi', \psi')=0,
	\]
	i.e., $(i\partial\overline{\partial}\phi+\xi',\psi')\in \ker DG^{tot}_{(\omega^{n-1},\psi)}=T_{(\omega^{n-1},\psi)} \mathcal{S}^{tot}_{r+2}(X,\mu)$. By virtue of (\ref{eq-der-of-G^tot}), this is equivalent to
	\[
	\begin{aligned}
		0&=\omega\wedge(i\partial\overline{\partial}\phi+\xi')-\big[\int_{X}{\omega\wedge(i\partial\overline{\partial}\phi+\xi')}\big]\mu\\
		&=[\omega\wedge i\partial\overline{\partial}\phi-\big(\int_{X}{\omega\wedge i\partial\overline{\partial}\phi}\big)\mu]+[\omega\wedge\xi'-\big(\int_{X}{\omega\wedge\xi'}\big)\mu].
	\end{aligned}
	\]
	Thus we are going to find an $(i\partial\overline{\partial}\phi+\xi',\psi')\in \ker DG^{tot}_{(\omega^{n-1},\psi)}$, such that 
	\[
	\omega\wedge i\partial\overline{\partial}\phi-\big(\int_{X}{\omega\wedge i\partial\overline{\partial}\phi}\big)\mu=-[\omega\wedge\xi'-\big(\int_{X}{\omega\wedge\xi'}\big)\mu].
	\]
	Notice that 
	\[
	\int_{X}{[\omega\wedge\xi'-\big(\int_{X}{\omega\wedge\xi'}\big)\mu]}=0
	\]
	is a direct result of our assumption. Moreover, $DG_{\varphi_{0}}$ is surjective at $\varphi_{0}\in\mathcal{S}_{r+2}(p(z),\mu)$ by virtue of Lemma \ref{lem-G-submersion}. Here $\varphi_{0}$ is determined by 
	\[
	\omega^{n-1}=\omega^{n-1}_{p(z)}+i\partial\overline{\partial}\varphi_{0}.
	\] 
	Then the existence of such $\phi$ is ensured by the surjectivity of $DG_{\varphi_{0}}$. And the choice of $\psi'$ does not affect our goal as long as it is in $K$. Thus 
	\[
	[\xi]_{\text{BC}}=Dp_{(\omega^{n-1},\psi)}(i\partial\overline{\partial}\phi+\xi',\psi')
	\]
	for $(i\partial\overline{\partial}\phi+\xi',\psi')$ chosen above. And the surjectivity of $Dp_{(\omega^{n-1},\psi)}$ is obtained.
	
	For the second part, we notice that the short exact sequence induced by $Dp_{(\omega^{n-1},\psi)}$ 
	\[
	0\rightarrow \ker Dp_{(\omega^{n-1},\psi)}\hookrightarrow \ker DG^{tot}_{(\omega^{n-1},\psi)}\overset{Dp_{(\omega^{n-1},\psi)}}{\longrightarrow}H^{n-1,n-1}_{\text{BC}}(X,\mathbb{R})\rightarrow 0.
	\]
	naturally splits as a result of the fact that 
	\[
	\dim_{\mathbb{R}}H^{n-1,n-1}_{\text{BC}}(X,\mathbb{R})<+\infty.
	\]
	This is a well-known property of every compact complex manifold. Here 
	\[
	T_{[\omega^{n-1}]_{\text{BC}}}\mathcal{B}(X)=H^{n-1,n-1}_{\text{BC}}(X,\mathbb{R})
	\]
	is the $(n-1,n-1)$-th real Bott-Chern cohomology group of $X$. Therefore, $\ker Dp_{(\omega^{n-1},\psi)}$ is a split subspace of 
	\[
	T_{(\omega^{n-1},\psi)}\mathcal{S}^{tot}_{r+2}(X,\mu):=\ker DG^{tot}_{(\omega^{n-1},\psi)}.
	\]
	Hence the proof is complete.
\end{proof}

As a direct result of Lemma \ref{lem-p:S^tot->B-is-submersion} and Theorem \ref{thm-contractible-S-deformation-retract-of-P}, we obtain the following theorem.
\begin{theorem}\label{thm-p-is-fiber-bundle}
	Under the setting above, we assume that $X$ admits a smooth sub-astheno-K\"ahler metric $\omega_{-}$, i.e.,  
	\[
	i\partial\overline{\partial}\omega^{n-2}_{-}\leqslant 0.
	\]
	Then $p:\mathcal{S}^{tot}_{r+2}(X)\rightarrow \mathcal{B}(X)$ is a split submersion over $\mathcal{B}(X)$ with contractible fiber $\mathcal{S}_{r+2}([\omega^{n-1}]_{\text{BC}},\mu)$ at $[\omega^{n-1}]_{\text{BC}}\in \mathcal{B}(X)$.
\end{theorem}

\section{Weak Estimate of The Twisted Constant}\label{Sect-twi-const}

In this section, we always assume that $X$ is an $n$-dimensional compact K\"ahler manifold. We denote the K\"ahler cone of $X$ by
\[
\mathcal{K}(X):=\{[\omega]_{\text{BC}}\in H^{1,1}_{\mathrm{BC}}(X,\mathbb{R})\mid \text{$\omega$ is a K\"ahler metric on $X$}\}.
\]
And we denote the balanced map introduced in \cite{FX14} by
\[
\begin{aligned}
	\mathbf{b}:\mathcal{K}(X)&\rightarrow\mathcal{B}(X)\\
	[\omega]_{\text{BC}}&\mapsto [\omega^{n-1}]_{\text{BC}}.
\end{aligned}
\]
Now we recall the following interesting phenomenon observed by Fu, Wang and Wu in \cite{FWW10}. Theorem \ref{thm-FWW10} above (cf. \cite[Theorem 2]{FWW10}) implies that when $\omega_{0}$ is K\"ahler metric, the twisted constant $C(\varphi)$ of the equation
\begin{equation}\label{eq-ori-ft-eq}
	\left\{
	\begin{aligned}
		&\omega^{n-1}_{\varphi}=\omega^{n-1}_{0}+i\partial\overline{\partial}\varphi>0,\\
		&\omega^{n}_{\varphi}=C(\varphi)i^{n^2}\Omega\wedge\overline{\Omega}
	\end{aligned}
	\right.
\end{equation}
reaches its maximum if and only if  $\omega_{\varphi}$ is a Calabi-Yau metric. This means that Calabi-Yau metric $\omega_{\varphi}$ is the unique form-type Calabi-Yau metric which maximizes the twisted constant $C(\varphi)$. Motivated by their result, we hope to find a form-type Calabi-Yau metric in the solutions of (\ref{eq-ori-ft-eq})( or more generally, (\ref{eq-ft-CY})) when 
\[
[\omega^{n-1}_{0}]_{\text{BC}}\in \mathcal{B}(X)\setminus\mathbf{b}(\mathcal{K}(X))
\]
so that $C(\varphi)$ is maximized or minimized. And the non-uniqueness of solutions to equation (\ref{eq-ft-CY}) creates a chance for us to find a canonical balanced metric in this way.
\begin{definition}\label{def-extremal-metric}
	If $\varphi$ locally minimizes or maximizes $C(\varphi)$ in $\mathcal{S}_{r+2}([\omega^{n-1}_{0}]_{\text{BC}},\mu)$ with respect to (\ref{eq-ft-CY}), $\omega_{\varphi}$ is said to be an extremal form-type Calabi-Yau metric.
\end{definition}

Before we prove our weak estimate, we need to introduce the volume function of pseudo-effective $(n-1,n-1)$-classes defined by Xiao in \cite{Xiao17}.

\begin{definition}[\cite{Xiao17}]\label{def-vol-psd-eff-cls}
	Let $X$ be a compact K\"ahler manifold of dimension $n$ and $\xi$ be a pseudo-effective $(n-1,n-1)$-class. Then the volume of $\xi$ is 
	\[
	\widehat{vol}_{nb}(\xi)=\inf_{\text{$A$ big and nef $(1,1)$-class}}{\big(\frac{A\cdot \xi}{vol(A)^{\frac{1}{n}}}\big)^{\frac{n}{n-1}}}.
	\]
	Here the subscript $nb$ implies that the volume function is defined with respect to nef and big cone of Bott-Chern $(1,1)$-classes on $X$. 
\end{definition}
Here $vol(A)$ is equal to the top intersection number of the big and nef class $A$, i.e.,
\[
vol(A)=A^{n},
\]
thanks to the nefness of $A$. Now we give an explicit weak estimate of the twisted constant in terms of $\widehat{vol}_{nb}([\omega^{n-1}_{0}]_{\text{BC}})$ for a balanced class $[\omega^{n-1}_{0}]_{\text{BC}}$. Though the estimate here is coarser than that in the first part of the series, it is, however, more convenient in our restriction of the extremal twisted constant, as well as that of the extremal form-type Calabi-Yau metric. 

\begin{theorem}\label{thm-est-twisted-const}
	Assume that $X$ is an $n$-dimensional compact K\"ahler manifold. Let $\omega_{0}$ be a balanced metric of $X$. Then for every $\varphi\in \mathcal{S}_{r+2}([\omega^{n-1}_{0}]_{\text{BC}},\mu)$ with respect to (\ref{eq-ft-CY}), we have
	\[
	C(\varphi)\leqslant\widehat{vol}_{nb}([\omega^{n-1}_{0}]_{\text{BC}}).
	\]
\end{theorem}

\begin{proof}
	Assume that $\varphi\in \mathcal{S}_{r+2}([\omega^{n-1}_{0}]_{\text{BC}},\mu)$. For any $\kappa\in \mathcal{K}(X)$, there exists a K\"ahler metric $\tilde{\omega}\in\kappa$, such that 
	\[
	c\tilde{\omega}^{n}_{K}=\omega^{n}_{\varphi}(=C(\varphi)\mu),
	\]
	by Yau's solution of the complex Monge-Amp\`ere equation on compact K\"ahler manifolds in \cite{Yau78}. Here $c$ is a positive constant. Now we estimate the intersection number of $[\omega^{n-1}_{0}]_{\text{BC}}$ and $[\omega_{K}]_{\text{BC}}$.
	\[
	\begin{aligned}
		[\omega^{n-1}_{0}]_{\text{BC}}\cdot [\omega_{K}]_{\text{BC}}&=[\omega^{n-1}_{\varphi}]_{\text{BC}}\cdot [\tilde{\omega}_{K}]_{\text{BC}}\\
		&=\int_{X}{\omega^{n-1}_{\varphi}\wedge \tilde{\omega}_{K}}\\
		&=\int_{X}{\frac{\omega^{n-1}_{\varphi}\wedge \tilde{\omega}_{K}}{\tilde{\omega}^{n}_{K}}\tilde{\omega}^{n}_{K}}\\
		&\geqslant \int_{X}{\big(\frac{\omega^{n}_{\varphi}}{\tilde{\omega}^{n}_{K}}\big)^{\frac{n-1}{n}}\tilde{\omega}^{n}_{K}}\\
		&=\int_{X}{c^{\frac{n-1}{n}}\tilde{\omega}^{n}_{K}}\\
		&=c^{\frac{n-1}{n}}[\tilde{\omega}_{K}]^{n}_{\text{BC}}\\
		&=c^{\frac{n-1}{n}}[\omega_{K}]^{n}_{\text{BC}}.
	\end{aligned}
	\]
	The only inequality above follows by an application of the AM-GM inequality. Thus, 
	\[
	\begin{aligned}
		\int_{X}{\omega^{n}_{\varphi}}&=\int_{X}{c\tilde{\omega}^{n}_{K}}\\
		&=c[\tilde{\omega}_{K}]^{n}_{\text{BC}}\\
		&\leqslant [\tilde{\omega}_{K}]^{n}_{\text{BC}}\big(\frac{[\omega^{n-1}_{0}]_{\text{BC}}\cdot [\omega_{K}]_{\text{BC}}}{vol([\omega_{K}]_{\text{BC}})}\big)^{\frac{n}{n-1}}\\
		&=vol([\omega_{K}]_{\text{BC}})\big(\frac{[\omega^{n-1}_{0}]_{\text{BC}}\cdot [\omega_{K}]_{\text{BC}}}{vol([\omega_{K}]_{\text{BC}})}\big)^{\frac{n}{n-1}}\\
		&=\big(\frac{[\omega^{n-1}_{0}]_{\text{BC}}\cdot [\omega_{K}]_{\text{BC}}}{vol([\omega_{K}]_{\text{BC}})^{\frac{1}{n}}}\big)^{\frac{n}{n-1}}.
	\end{aligned}
	\]
	As $[\omega_{K}]_{\text{BC}}$ varies over the K\"ahler cone $\mathcal{K}(X)$, we find out that 
	\begin{equation}\label{eq-estm-vol-in-tw}
		\int_{X}{\omega^{n}_{\varphi}}\leqslant \inf_{\text{$[\omega_{K}]_{\text{BC}}$ K\"ahler class}}{\big(\frac{[\omega^{n-1}_{0}]_{\text{BC}}\cdot [\omega_{K}]_{\text{BC}}}{vol([\omega_{K}]_{\text{BC}})^{\frac{1}{n}}}\big)^{\frac{n}{n-1}}}.
	\end{equation}
	Then we notice that the right hand side is continuous with respect to $[\omega_{K}]_{\text{BC}}$ even if $[\omega_{K}]_{\text{BC}}$ is only big and nef. Thus the right hand side of (\ref{eq-estm-vol-in-tw}) is equal to $\widehat{vol}_{nb}([\omega^{n-1}_{0}]_{\text{BC}})$ by virtue of the fact that the nef cone $\overline{\mathcal{K}(X)}$ contains the big and nef cone of $X$. Therefore, we have 
	\[
	C(\varphi)=\frac{\int_{X}{\omega^{n}_{\varphi}}}{\int_{X}{\mu}}\leqslant \frac{\widehat{vol}_{nb}([\omega^{n-1}_{0}]_{\text{BC}})}{\int_{X}{\mu}}=\widehat{vol}_{nb}([\omega^{n-1}_{0}]_{\text{BC}}).
	\]
	The last equality above is due to the assumption that
	\[
	\int_{X}{\mu}=1.
	\]
	Moreover, when $\omega_{0}$ is a K\"ahler metric there exists a unique $\tilde{\omega}\in[\omega_{0}]_{\text{BC}}$, such that 
	\[
	\tilde{\omega}^{n}=vol([\omega_{0}]_{\text{BC}})\mu.
	\]
	On the other hand, 
	\[
	[\tilde{\omega}^{n-1}]_{\text{BC}}=[\omega^{n-1}_{0}]_{\text{BC}},\quad \widehat{vol}_{nb}([\omega^{n-1}_{0}]_{\text{BC}})=vol([\omega_{0}]_{\text{BC}}),
	\]
	so the upper bound is reached by $\tilde{\omega}^{n-1}\in[\omega^{n-1}_{0}]_{\text{BC}}$. The uniqueness of $\tilde{\omega}^{n-1}$ is by the equality condition of the AM-GM inequality applied above.
\end{proof}

We remark that Theorem \ref{thm-est-twisted-const} is one of the main results in the thesis of the second author. And the proof of Theorem \ref{thm-est-twisted-const} is inspired by \cite[Theorem 5.7]{LX17}.

\section{$k$-Gauduchon Equations}\label{Sect-k-Gaud-eq}

In this section, we first give a short introduction to the $k$-Gauduchon equation introduced by Fu, Wang and Wu in \cite{FWW13}. Then we discuss the paired $k$-Gauduchon equation which is important in the proof of Theorem \ref{thm-intr-main-thm}.

\begin{theorem}[\cite{FWW13}]\label{thm-k-gaud-eq-FWW13}
	Let $(X,\omega)$ be an $n$-dimensional compact Hermitian manifold and $\omega\in C^{\infty}(X,\Lambda^{1,1}_{\mathbb{R}})$. Then for any integer $k\in [1,n-1]$, there exists a unique constant $\gamma_{k}$ and a function $v\in C^{\infty}(X,\mathbb{R})$ satisfying that 
	\begin{equation}\label{eq-k-gaud-eq}
		i\partial\overline{\partial}(e^{v}\omega^{k})\wedge\omega^{n-k-1}=\gamma_{k}e^{v}\omega^{n}.
	\end{equation}
	The solution $v$ of (\ref{eq-k-gaud-eq}) is unique up to a constant. In particular, when $k=n-1$, we have $\gamma_{n-1}=0$. If $\omega$ is K\"ahler, then $\gamma_{k}=0$ and $v$ is a constant for each $1\leqslant k\leqslant n-1$.
\end{theorem}

Motivated by Theorem \ref{thm-k-gaud-eq-FWW13}, for a compact Hermitian manifold $(X,\omega)$, the $k$-Gauduchon sign of $\omega$ can be defined.

\begin{definition}\label{def-k-gaud-sign}
	Let $(X,\omega)$ be an $n$-dimensional compact Hermitian manifold and $\omega$ is of class $C^{\infty}$. Assume that $\gamma_{k}$ is the twisted constant of the equation (\ref{eq-k-gaud-eq}) with respect to $\omega$. Then we call
	\[
	\operatorname{sgn}_{k}(\omega)=\operatorname{sgn}(\gamma_{k})\:=\left\{ \begin{aligned}
		1&,\qquad \text{ if }\gamma_{k}>0,\\
		0&,\qquad \text{ if }\gamma_{k}=0,\\
		-1&,\qquad \text{ if }\gamma_{k}<0
	\end{aligned}
	\right.
	\]
	the $k$-Gauduchon sign of $\omega$.
\end{definition}

Let us denote the set of smooth Hermitian metrics on $X$ by $\mathfrak{M}$. Then $\gamma_{k}$ is continuous with respect to $\omega\in\mathfrak{M}$ by Fu, Wang and Wu's work in \cite{FWW13}. With this in mind, they proved that if 
\[
\{-1,1\}\subset \Xi_{k}(X):=\operatorname{sgn}_{k}(\mathfrak{M}),
\]
the continuity of $\gamma_{k}$ will imply that $0\in \Xi_{k}(X)$. This exactly means that $X$ admits a $k$-Gauduchon metric, i.e., a Hermitian metric $\omega$ such that 
\[
i\partial\overline{\partial}(\omega^{k})\wedge\omega^{n-k-1}=0.
\]
When Fu, Wang and Wu tried to figure out the existence of $k$-Gauduchon metrics, they moreover found out that 
\[
1\in \Xi_{1}(X),
\]
for every compact complex $3$-fold $X$. Now we give the following observation as a partial generalization of their result.

\begin{theorem}[Theorem \ref{thm-intr-sigma-1-balance=1}]\label{thm-sigma_1=1-balanced}
	Let $(X,\omega)$ be an $n$-dimensional compact balanced manifold( $n\geqslant 3$). Assume that $\omega$ is not a K\"ahler metric and that $k\in[1,n-2]\cap \mathbb{N}$. Then 
	\[
	\operatorname{sgn}_{k}(\omega)=1.
	\]
\end{theorem}
We mention that this theorem has been obtained by Ivanov and Papadopoulos in \cite[Lemma 3.7]{IP13} even for every locally conformal K\"ahler manifold( with $k$-Gauduchon sign $-1$) in \cite[Proposition 3.8]{IP13}. In order to obtain this result, we need the following lemma found in \cite[Corollary 15]{FWW13}.

\begin{lemma}[\cite{FWW13}]\label{lem-FWW13-Cor15}
	Let $(X,\omega)$ be an $n$-dimensional compact balanced manifold. Then, for each $1\leqslant k\leqslant n-2$, we have $\gamma_{k}>0$ if 
	\[
	\frac{i}{2}\int_{X}{\partial\overline{\partial}\omega^{k}\wedge \omega^{n-1-k}}>0.
	\]
\end{lemma}

Now we give the proof of Theorem \ref{thm-sigma_1=1-balanced}.

\begin{proof}[Proof of Theorem \ref{thm-sigma_1=1-balanced}]
	As $\omega$ is a balanced metric, we have 
	\[
	\begin{aligned}
		0&=i\partial\overline{\partial}(\omega^{n-1})\\
		&=(n-1)i\partial\overline{\partial}\omega\wedge \omega^{n-2}-(n-1)(n-2)i\overline{\partial}\omega\wedge \partial\omega\wedge \omega^{n-3}.
	\end{aligned}
	\]
	By virtue of the fact that $n\geqslant 3$, we have 
	\begin{equation}\label{eq-proof-of-sig_1=1}
		i\partial\overline{\partial}\omega\wedge \omega^{n-2}=(n-2)i\overline{\partial}\omega\wedge\partial\omega\wedge \omega^{n-3}.
	\end{equation}
	Notice that $\omega$ is a balanced metric, the torsion $\overline{\partial}\omega$ is a primitive form(i.e., a form of trace zero with respect to $\omega$), and the right hand side of equation (\ref{eq-proof-of-sig_1=1}) is non-negative by Hodge-Riemann theoretic analysis of the polarization with respect to $\omega$. By the assumption that $\omega$ is not K\"ahler, we find that the right hand side of (\ref{eq-proof-of-sig_1=1}) is strictly positive on some open subset of $X$. Then we have 
	\[
	\begin{aligned}
		\int_{X}{i\partial\overline{\partial}\omega^{k}\wedge \omega^{n-1-k}}&=\int_{X}{(ik\partial\overline{\partial}\omega\wedge\omega^{n-2}-ik(k-1)\overline{\partial}\omega\wedge\partial\omega\wedge\omega^{n-3})}\\
		&=\int_{X}{[k(n-2)-k(k-1)]i\overline{\partial}\omega\wedge\partial\omega\wedge\omega^{n-3}}\\
		&=k(n-1-k)\int_{X}{i\overline{\partial}\omega\wedge\partial\omega\wedge\omega^{n-3}}>0.
	\end{aligned}
	\]
	Therefore, for $k\in [1,n-2]\cap\mathbb{N}$, we derive that
	\[
	\operatorname{sgn}_{k}(\omega)=1
	\]
	by Lemma \ref{lem-FWW13-Cor15}.
\end{proof}

\begin{corollary}\label{cor-1-in-Xi_1-X-balanced}
	Assume that $X$ is an $n$-dimensional compact balanced manifold( $n\geqslant 3$) with a balanced metric $\omega$ which is not K\"ahler. Then
	\[
	1\in \Xi_{1}(X).
	\]
\end{corollary}

In order to analyse the Euler-Lagrange equation of extremal form-type Calabi-Yau metrics, we need a variant of the $k$-Gauduchon equation, namely, the paired $k$-Gauduchon equation with respect to a pair $(\omega_{1},\omega_{2})$ of Hermitian metrics. And by the existence, uniqueness and regularity of the semilinear equations developed in \cite{FWW13}, we obtain the proposition below.

\begin{proposition}\label{prop-paired-k-Gaud-equation}
	Let $X$ be an $n$-dimensional compact complex manifold. Let $(\omega_{1},\omega_{2})$ be a pair of Hermitian metrics on $X$ of class $C^{l+2,\alpha}$ and $C^{l,\alpha}$, respectively. Here $l$ is an integer which is at least $n+4$, and $\alpha\in(0,1)$. Then for any integer $k\in [1,n-1]$, there exists a unique constant $\hat{\gamma}_{k}$ and a function $v$ of class $C^{l+2,\alpha}$ satisfying that 
	\begin{equation}\label{eq-pair-k-gaud-eq}
		i\partial\overline{\partial}(e^{v}\omega^{k}_{1})\wedge \omega^{n-k-1}_{2}=\hat{\gamma}_{k}e^{v}\omega^{n}.
	\end{equation}
	Here $\omega$ is a Hermitian metric such that 
	\[
	\omega^{k}_{1}\wedge \omega^{n-k-1}_{2}=\omega^{n-1}.
	\]
	Moreover, the solution $v$ to the equation (\ref{eq-pair-k-gaud-eq}) is unique up to a constant.
\end{proposition}

We will call equation (\ref{eq-pair-k-gaud-eq}) the paired $k$-Gauduchon equation with respect to $(\omega_{1},\omega_{2})$(of Hermitian metrics of class $C^{l+2,\alpha}$ and $C^{l,\alpha}$, respectively).

Similar to the case of $k$-Gauduchon equation, we give the following definition.

\begin{definition}\label{def-paired-k-Gaud-sign}
	Assume the setting above. Let $X$ be an $n$-dimensional compact complex manifold and $(\omega_{1},\omega_{2})$ be a pair of Hermitian metrics on $X$ of class $C^{l+2,\alpha}$ and $C^{l,\alpha}$, respectively. Here $l$ and $\alpha$ are restricted as above. Suppose that for an integer $k\in [1,n-1]$, $\hat{\gamma}_{k}$ is the twisted constant with respect to equation (\ref{eq-pair-k-gaud-eq}). Then we call
	\[
	\widehat{\operatorname{sgn}}_{k}(\omega_{1},\omega_{2})=\operatorname{sgn}(\hat{\gamma}_{k})\:=\left\{ \begin{aligned}
		1&,\qquad \text{ if }\hat{\gamma}_{k}>0,\\
		0&,\qquad \text{ if }\hat{\gamma}_{k}=0,\\
		-1&,\qquad \text{ if }\hat{\gamma}_{k}<0
	\end{aligned}
	\right.
	\]
	the paired $k$-Gauduchon sign of $(\omega_{1},\omega_{2})$.
\end{definition}

We note that sometimes $\widehat{\operatorname{sgn}}_{k}(\omega_{1},\omega_{2})$ can be predetermined by the integrability condition. For example, if $\omega_{a}$ is an astheno-K\"ahler metric of class $C^{l,\alpha}$ on a compact manifold $X$ of dimension $n$, we always have
\[
\widehat{\operatorname{sgn}}_{1}(\omega_{1},\omega_{a})=0,
\]
for any Hermitian metric $\omega_{1}$ of class $C^{l+2,\alpha}$ on $X$. This can be deduced from 
\[
\begin{aligned}
	\hat{\gamma}_{1}\int_{X}{\omega^{n}}&=\int_{X}{i\partial\overline{\partial}(e^{v}\omega_{1})\wedge\omega^{n-2}_{a}}\\
	&=\int_{X}{e^{v}\omega_{1}\wedge i\partial\overline{\partial}(\omega^{n-2}_{a})}\\
	&=0.
\end{aligned}
\]
Here $\omega$ is determined by $(\omega_{1},\omega_{2})=(\omega_{1},\omega_{a})$ in the sense of Proposition \ref{prop-paired-k-Gaud-equation}. Similarly, if $\omega_{-}$ is a smooth sub-astheno-K\"ahler metric, i.e.,  
\[
i\partial\overline{\partial}\omega^{n-2}_{-}\leqslant 0,
\]
the paired $1$-Gauduchon sign $\widehat{\operatorname{sgn}}_{1}(\omega_{1},\omega_{-})$ can only take values in $\{-1,0\}$. There is another interesting observation we are want to mention. For an arbitrary Hermitian metric $\omega$ on $X$, we claim that 
\[
\hat{\gamma}_{n-2}(\omega_{-},\omega)\leqslant 0,
\]
if $\omega_{-}$ is a sub-astheno-K\"ahler metric. As for any $C^{2}$-function $v$, we have 
\[
i\partial\overline{\partial}(e^{v}\omega^{n-2}_{-})\wedge\omega(z_{0})=i\partial\overline{\partial}(e^{v})\wedge\omega^{n-2}_{-}\wedge\omega+ie^{v}\partial\overline{\partial}\omega^{n-2}_{-}\wedge\omega\leqslant 0
\]
at a maximum point $z_{0}$ of $v$ in $X$. This forces the inequality claimed above. The claim exactly helps us to find the $\ker L'_{\varphi_{0}}$ in the proof of Lemma \ref{lem-G-submersion}. These observations are indispensable in our discussion of extremal form-type Calabi-Yau metrics.

\section{Euler-Lagrange Equation}\label{Sect-Crit-Eq}

Now we want to figure out the case in which $C(\varphi)$ is minimized or maximized at $\varphi\in \mathcal{S}_{r+2}([\omega^{n-1}_{0}]_{\text{BC}},\mu)$. And in this section, we are going to tackle the problem by the Lagrange multiplier method. In order to apply the method, we need the Lagrange function $L$ of the constraint optimization problem below.
\[
\begin{aligned}
	\mathcal{L}:\mathcal{P}_{r+2}([\omega^{n-1}_{0}]_{\text{BC}})&\times D'^{0,0}(X)\longrightarrow\mathbb{R}\\
	(\varphi&,\lambda)\mapsto \int_{X}{\omega^{n}_{\varphi}}+\langle\lambda,G(\varphi)\rangle.
\end{aligned}
\]
Here $D'^{0,0}(X)$ is the space of restricted $(0,0)$-current of order $r+\alpha$ on $X$, i.e., 
\[
D'^{0,0}(X)=\mathcal{E}^{r,\alpha}(X,\Lambda^{n,n}_{\mathbb{R}})^{\ast}\subset C^{r,\alpha}(X,\Lambda^{n,n}_{\mathbb{R}})^{\ast}.
\]
(the inclusion is in the sense of Hahn-Banach extension theorem), $C^{r,\alpha}(X,\Lambda^{n,n}_{\mathbb{R}})^{\ast}$ is the H\"older distribution space defined in \cite{MP19,CS25}, and $G$ is the characterizing operator given by Definition \ref{def-def-operator-of-fy-CY}. As we only deal with the space of top forms on $X$, the distribution theory of real order introduced by Mi\v{s}ur and Palle in \cite{MP19} suffices for our case.

If we hope to apply the Lagrange multiplier method to our problem, we will need the fact that $G$ is a split submersion at $\varphi_{0}\in\mathcal{S}_{r+2}([\omega^{n-1}_{0}]_{\text{BC}},\mu)$, i.e.,  
\[
\begin{aligned}
	DG_{\varphi_{0}}:C^{r+2,\alpha}(X,\Lambda^{n-2,n-2}_{\mathbb{R}})&\rightarrow \mathcal{E}^{r,\alpha}(X,\Lambda^{n,n}_{\mathbb{R}})\\
	\phi\mapsto \frac{n}{n-1}&\big(i\partial\overline{\partial}\phi\wedge\omega_{\varphi_{0}}-\frac{\int_{X}{i\partial\overline{\partial}\phi\wedge\omega_{\varphi_{0}}}}{\int_{X}{\omega^{n}_{\varphi_{0}}}}\omega^{n}_{\varphi_{0}}\big)
\end{aligned}
\]
is surjective and that $DG_{\varphi_{0}}$ induces a split short exact sequence when $\varphi_{0}\in \mathcal{S}_{r+2}([\omega^{n-1}_{0}]_{\text{BC}},\mu)$. This is sufficient by \cite[Theorem 1, Chapter 1]{IT79} or \cite[Proposition 5.32]{GP16}. For convenience, we recall the proposition below.

\begin{proposition}\label{prop-lag-mult-method}
	Assume that $Y_{1}$ and $Y_{2}$ are two Banach spaces, $E$ and $\hat{E}$(the convex hull of $E$) are two non-empty open subsets of $Y_{1}$, $f:\hat{E}\rightarrow \mathbb{R}$, $h:E\rightarrow Y_{2}$ are two maps, $M=\{u\in E\mid h(u)=0\}$, $u_{0}\in M$, $f$ is Fr\'echet differentiable at $u_{0}$ and $h$ is a split submersion at $u_{0}$. Then $u_{0}$ is a critical point of $f_{M}=f|_{M}$ if and only if there exists $y^{\ast}\in Y^{\ast}_{2}$ such that 
	\[
	Df_{u_{0}}-\langle y^{\ast},Dh_{u_{0}}\rangle=0.
	\] 
\end{proposition}

Fortunately, $G$ is a split submersion at $\varphi_{0}\in\mathcal{S}_{r+2}([\omega^{n-1}_{0}]_{\text{BC}},\mu)$ if $X$ admits a smooth sub-astheno-K\"ahler metric $\omega_{-}$ in our setting by Lemma \ref{lem-G-submersion}. Thus, the condition is satisfied in our case, and the Lagrange multiplier method can be applied without hesitation. Besides, we remark that one is able to pose a condition in terms of $\widehat{\operatorname{sgn}}_{n-2}$ in Definition \ref{def-paired-k-Gaud-sign}, so as to give a sufficient condition that $G$ is a split submersion at $\varphi_{0}\in \mathcal{S}_{r+2}([\omega^{n-1}_{0}]_{\text{BC}},\mu)$.

With the preparations above, we apply the Lagrange multiplier method now. Firstly, we notice that 
\[
D\mathcal{L}_{(\varphi_{0},\lambda_{0})}(0,\lambda)=0,\qquad \forall \lambda\in D'^{0,0}(X)
\]
is equivalent to the fact that $\varphi_{0}\in \mathcal{S}_{r+2}([\omega^{n-1}_{0}]_{\text{BC}},\mu)$. Next, we derive the Euler-Lagrange equation under the condition $\varphi_{0}\in\mathcal{S}_{r+2}([\omega^{n-1}_{0}]_{\text{BC}},\mu)$ below.  
\[
\begin{aligned}
	0&=D\mathcal{L}_{(\varphi_{0},\lambda_{0})}(\phi,0)\\
	&=\lim_{t\rightarrow 0}{\frac{1}{t}\big[(\int_{X}{\omega^{n}_{\varphi_{0}+t\phi}}-\int_{X}{\omega^{n}_{\varphi_{0}}})+\langle\lambda_{0},\omega^{n}_{\varphi_{0}+t\phi}-\omega^{n}_{\varphi_{0}}-\big(\int_{X}{\omega^{n}_{\varphi_{0}+t\phi}}-\int_{X}{\omega^{n}_{\varphi_{0}}}\big)\mu\rangle\big]}\\
	&=\frac{n}{n-1}\int_{X}{\omega_{\varphi_{0}}\wedge i\partial\overline{\partial}\phi}+\frac{n}{n-1}\langle\lambda_{0},\omega_{\varphi_{0}}\wedge i\partial\overline{\partial}\phi-\big(\int_{X}{\omega_{\varphi_{0}}\wedge i\partial\overline{\partial}\phi}\big)\mu\rangle\\
\end{aligned}
\]

\[
\begin{aligned}
	&=\frac{n}{n-1}\langle\omega_{\varphi_{0}},i\partial\overline{\partial}\phi\rangle+\frac{n}{n-1}\langle\lambda_{0},\omega_{\varphi_{0}}\wedge i\partial\overline{\partial}\phi-\big(\int_{X}{\omega_{\varphi_{0}}\wedge i\partial\overline{\partial}\phi}\big)\frac{\omega^{n}_{\varphi_{0}}}{\int_{X}{\omega^{n}_{\varphi_{0}}}}\rangle\\
	&=\frac{n}{n-1}\langle i\partial\overline{\partial}\omega_{\varphi_{0}},\phi\rangle+\frac{n}{n-1}\langle i\partial\overline{\partial}(\lambda_{0}\omega_{\varphi_{0}}),\phi\rangle-\frac{n}{n-1}\langle i\partial\overline{\partial}(\overline{\lambda}^{\varphi_{0}}_{0}\omega_{\varphi_{0}}),\phi\rangle\\
	&=\frac{n}{n-1}\langle i\partial\overline{\partial}[(1+\lambda_{0}-\overline{\lambda}^{\varphi_{0}}_{0})\omega_{\varphi_{0}}],\phi\rangle,\qquad \forall\, \phi\in C^{r+2,\alpha}(X,\Lambda^{n-2,n-2}_{\mathbb{R}}).
\end{aligned}
\]
We recall that the smooth volume form $\mu$ is normalized in our setting. Here, the fourth equality holds by virtue of the assumption that $\varphi_{0}\in\mathcal{S}_{r+2}([\omega^{n-1}_{0}]_{\text{BC}},\mu)$, and 
\[
\overline{\lambda}^{\varphi_{0}}_{0}:=\frac{\langle \lambda_{0},\omega^{n}_{\varphi_{0}}\rangle}{\int_{X}{\omega^{n}_{\varphi_{0}}}}.
\]
Whence we obtain the Euler-Lagrange equation
\begin{equation}\label{eq-crit-extr-metr-eq}
	i\partial\overline{\partial}[(1+\lambda_{0}-\overline{\lambda}^{\varphi_{0}}_{0})\omega_{\varphi_{0}}]=0.
\end{equation}
We remark that the term $\overline{\lambda}^{\varphi_{0}}_{0}$ ensures the independence of the choices of the extension of $\lambda_{0}$ in $C^{r,\alpha}(X,\Lambda^{n,n}_{\mathbb{R}})^{\ast}$. 

To conclude the discussion above, we give the following theorem.
\begin{theorem}[Theorem \ref{thm-intr-criterial-eq}]\label{thm-crite-eq-extr-metric}
	Under the setting above, if $\omega_{\varphi_{0}}$ is an extremal form-type Calabi-Yau metric with respect to (\ref{eq-ft-CY}), there must exist a weak solution $\lambda_{0}\in D'^{0,0}(X)$ to equation (\ref{eq-crit-extr-metr-eq}). 
\end{theorem}
According to Theorem \ref{thm-crite-eq-extr-metric}, we give the following definition.
\begin{definition}\label{def-criterion-eq}
	Under the assumptions above, we call (\ref{eq-crit-extr-metr-eq}) the Euler-Lagrange equation of extremal form-type Calabi-Yau metrics with respect to $\omega_{\varphi_{0}}$.
\end{definition}

With the help of the preparation above, we are ready to derive the main theorem of the paper.

\begin{theorem}[Theorem \ref{thm-intr-main-thm}]\label{thm-main-thm}
	Assume that $(X,\omega_{0})$ is a compact balanced manifold with a smooth sub-astheno-K\"ahler metric $\omega_{-}$, i.e., 
	\[
	i\partial\overline{\partial}\omega^{n-2}_{-}\leqslant 0.
	\]
	And let $r\in \mathbb{Z}\cap[n+6,\infty)$. Then $\omega_{\varphi_{0}}$ is an extremal form-type Calabi-Yau metric if and only if $\omega_{\varphi_{0}}$ is a K\"ahler form-type Calabi-Yau metric. In particular, if extremal form-type Calabi-Yau metric $\omega_{\varphi}$ on $X$ exists, then $X$ must be a K\"ahler manifold and $[\omega^{n-1}_{0}]\in \mathbf{b}(\mathcal{K}(X))$.
\end{theorem}

Before we give the proof of Theorem \ref{thm-main-thm}, we remark that Theorem \ref{thm-main-thm} implies that if $X$ is a compact complex balanced manifold $X$ which admits such $\omega_{-}$, there will be no non-K\"ahler extremal form-type Calabi-Yau metric on $X$.

\begin{proof}[Proof of Theorem \ref{thm-main-thm}]
	Firstly, we give the necessary part of the theorem. Assume that $\omega_{\varphi_{0}}$ is an extremal form-type Calabi-Yau metric on $X$. Then, by virtue of Theorem \ref{thm-crite-eq-extr-metric}, there is a distribution $\lambda_{0}\in D'^{0,0}(X)$, such that
	\[
	i\partial\overline{\partial}[(1+\lambda_{0}-\overline{\lambda}^{\varphi_{0}}_{0})\omega_{\varphi_{0}}]=0.
	\]
	And this clearly implies that 
	\[
	i\partial\overline{\partial}[(1+\lambda_{0}-\overline{\lambda}^{\varphi_{0}}_{0})\omega_{\varphi_{0}}]\wedge\omega^{n-2}_{-}=0.
	\]
	Here $\omega_{-}$ is the smooth sub-astheno-K\"ahler metric on $X$ in the assumption. According to Proposition \ref{prop-paired-k-Gaud-equation} and the discussion after Definition \ref{def-paired-k-Gaud-sign}, there exists a $v\in C^{r,\alpha}(X,\mathbb{R})$ and a unique non-positive constant $\hat{\gamma}_{1}$, such that
	\begin{equation}\label{eq-in-main-proof-pair-k-Gaud}
		i\partial\overline{\partial}(e^{v}\omega_{\varphi_{0}})\wedge\omega^{n-2}_{-}=\hat{\gamma}_{1} e^{v}\omega^{n}\leqslant 0.
	\end{equation} 
	Here $\omega$ is determined by 
	\[
	\omega^{n-1}=\omega_{\varphi_{0}}\wedge\omega^{n-2}_{-}.
	\]
	Now we denote 
	\[
	h=(1+\lambda_{0}-\overline{\lambda}^{\varphi_{0}}_{0})e^{-v}.
	\]
	Then 
	\begin{equation}\label{eq-1-proof-in-main-thm}
		i\partial\overline{\partial}(he^{v}\omega_{\varphi_{0}})\wedge\omega^{n-2}_{-}=0.
	\end{equation}
	And we notice that (\ref{eq-1-proof-in-main-thm}) is a linear elliptic partial differential equation of order $2$ with non-positive term of order $0$ with respect to $h$. Notice that 
	\[ 
	\begin{aligned}
		\tilde{L}:C^{r,\alpha}(X&,\mathbb{R})\longrightarrow \mathcal{E}^{r-2,\alpha}(X,\Lambda^{n,n}_{\mathbb{R}})\\
		f&\mapsto i\partial\overline{\partial}(fe^{v}\omega_{\varphi_{0}})\wedge\omega^{n-2}_{-}
	\end{aligned}
	\]
	is a uniformly elliptic linear operator with no term of order $0$ if $\omega_{-}$ is an astheno-K\"ahler metric. Then we are able to obtain the maximum principle on the subspace  
	\[
	\mathcal{E}^{r,\alpha}(X,\mathbb{R}):=\{f\in C^{r,\alpha}(X,\mathbb{R})\mid \int_{X}{f\omega^{n}_{\varphi_{0}}}=0\}\subset C^{r,\alpha}(X,\mathbb{R}).
	\]
	By the Fredholm alternative, the surjectivity of $\tilde{L}$ is ensured. Then by the standard Schauder theory of elliptic partial differential equations, we deduce that the distribution solution $h$ can be chosen to be of class $C^{r,\alpha}$ (For detailed discussion of the theory, we refer to \cite{Evan10,GT01}). On the other hand, if $\omega_{-}$ is not an astheno-K\"ahler metric, we consider the operator 
	\[
	\begin{aligned}
		\tilde{L}':C^{r,\alpha}(X&,\mathbb{R})\longrightarrow C^{r-2,\alpha}(X,\Lambda^{n,n}_{\mathbb{R}})\\
		f&\mapsto i\partial\overline{\partial}(fe^{v}\omega_{\varphi_{0}})\wedge \omega^{n-2}_{-}.
	\end{aligned}
	\] 
	And the Schauder theory can be applied to restrict $f$ in class $C^{r,\alpha}$ in a similar way. Thus by the maximum principle, we deduce that 
	\[
	h=B\in \mathbb{R}.
	\] 
	And by virtue of the integrability condition 
	\[
	\begin{aligned}
		\int_{X}{Be^{v}\omega^{n}_{\varphi_{0}}}&=\int_{X}{he^{v}\omega^{n}_{\varphi_{0}}}\\
		&=\int_{X}{(1+\lambda_{0}-\overline{\lambda}^{\varphi_{0}}_{0})\omega^{n}_{\varphi_{0}}}\\
		&=\int_{X}{\omega^{n}_{\varphi_{0}}},
	\end{aligned}
	\]
	we see that
	\[
	B=h=\frac{\int_{X}{\omega^{n}_{\varphi_{0}}}}{\int_{X}{e^{v}\omega^{n}_{\varphi_{0}}}}>0.
	\]
	Thus 
	\[
	\begin{aligned}
		i\partial\overline{\partial}(e^{v}\omega_{\varphi_{0}})\wedge \omega^{n-2}_{-}&=\frac{1}{B}i\partial\overline{\partial}(he^{v}\omega_{\varphi_{0}})\wedge\omega^{n-2}_{-}\\
		&=\frac{1}{B}i\partial\overline{\partial}[(1+\lambda_{0}-\overline{\lambda}^{\varphi_{0}}_{0})\omega_{\varphi_{0}}]\wedge\omega^{n-2}_{-}\\
		&=0.
	\end{aligned}
	\]
	Moreover,  
	\[
	1+\lambda_{0}-\overline{\lambda}^{\varphi_{0}}_{0}=Be^{v}=e^{v+\log B}.
	\]
	And by our assumption in the beginning, we can see that 
	\[
	i\partial\overline{\partial}(e^{v+\log B}\omega_{\varphi_{0}})=0.
	\]
	This clearly implies that 
	\begin{equation}\label{eq-2-proof-main-thm}
		i\partial\overline{\partial}(e^{v+\log B}\omega_{\varphi_{0}})\wedge\omega^{n-2}_{\varphi_{0}}=0.
	\end{equation}
	Then the left hand side of (\ref{eq-2-proof-main-thm}) is 
	\[
	\begin{aligned}
		i\partial\overline{\partial}(e^{v+\log B}\omega_{\varphi_{0}})\wedge\omega^{n-2}_{\varphi_{0}}=&i\partial(e^{v+\log B}\overline{\partial}v\wedge\omega_{\varphi_{0}}+e^{v+\log B}\overline{\partial}\omega_{\varphi_{0}})\wedge\omega^{n-2}_{\varphi_{0}}\\
		=&ie^{v+\log B}(\partial v\wedge\overline{\partial}v\wedge\omega_{\varphi_{0}}+\partial\overline{\partial}v\wedge \omega_{\varphi_{0}}-\overline{\partial}v\wedge\partial\omega_{\varphi_{0}}\\
		&+\partial v\wedge\overline{\partial}\omega_{\varphi_{0}}+\partial\overline{\partial}\omega_{\varphi_{0}})\wedge\omega^{n-2}_{\varphi_{0}}\\
		=&e^{v+\log B}(i\partial v\wedge \overline{\partial} v\wedge \omega^{n-1}_{\varphi_{0}}+i\partial\overline{\partial}v\wedge\omega^{n-1}_{\varphi_{0}}+i\partial\overline{\partial}\omega_{\varphi_{0}}\wedge\omega^{n-2}_{\varphi_{0}})
	\end{aligned}
	\]
	Here, the third equality is a direct consequence of the balancedness of $\omega_{\varphi_{0}}$. Then by (\ref{eq-2-proof-main-thm}) and the strict positivity of $e^{v+\log B}$, we find that 
	\begin{equation}\label{eq-3-proof-main-thm}
		i\partial v\wedge \overline{\partial} v\wedge \omega^{n-1}_{\varphi_{0}}+i\partial\overline{\partial}v\wedge\omega^{n-1}_{\varphi_{0}}+i\partial\overline{\partial}\omega_{\varphi_{0}}\wedge\omega^{n-2}_{\varphi_{0}}=0.
	\end{equation}
	Integrate it over $X$, we obtain the identity 
	\begin{equation}\label{eq-proof-main-thm-int-X}
		\int_{X}{(i\partial v\wedge\overline{\partial} v\wedge\omega^{n-1}_{\varphi_{0}}+i\partial\overline{\partial}\omega_{\varphi_{0}}\wedge\omega^{n-2}_{\varphi_{0}})}=0.
	\end{equation}
	by virtue of the compactness of $X$ and the fact that
	\[
	d\omega^{n-1}_{\varphi_{0}}=0.
	\]
	Similar to the argument in Theorem \ref{thm-sigma_1=1-balanced}, the terms 
	under the integral in the left hand side of (\ref{eq-proof-main-thm-int-X}) are non-negative. Then the regularity of $v$ and $\omega_{\varphi_{0}}$ implies that  
	\[
	d\omega_{\varphi_{0}}=0
	\]
	by virtue of equation (\ref{eq-proof-of-sig_1=1}) and the fact that $\overline{\partial}\omega_{\varphi_{0}}$ is a primitive form with respect to $\omega_{\varphi_{0}}$. Therefore, $\omega_{\varphi_{0}}$ must be a K\"ahler form-type Calabi-Yau metric. Thus the necessary part is complete.
	
	For the sufficient part, we notice that when $\omega_{\varphi_{0}}$ is a K\"ahler form-type Calabi-Yau metric, $X$ is naturally a compact K\"ahler manifold. Thus the assumptions of Theorem \ref{thm-est-twisted-const} are satisfied, and the explicit upper bound in Theorem \ref{thm-est-twisted-const} is reached by $\omega_{\varphi_{0}}$. We remark that the sufficient part is also expected by Theorem \ref{thm-FWW10} of Fu, Wang and Wu.
\end{proof}

\section{Some Remarks}\label{Sect-remark}

We notice that when $X$ admits a smooth sub-astheno-K\"ahler metric $\omega_{-}$, i.e., 
\[
i\partial\overline{\partial}\omega^{n-2}_{-}\leqslant 0,
\]
Theorem \ref{thm-main-thm} gives a negative answer to the guess by us in Section \ref{Sect-intro}. However, there is still certain possibility of the existence of non-K\"ahler canonical metrics. We collect some possibility in this section and pose some questions for future exploration. 

According to the idea of Fu, Wang and Wu in \cite{FWW13}, as well as Theorem \ref{thm-sigma_1=1-balanced}, we notice that the application of the existence of a smooth sub-astheno-K\"ahler metric $\omega_{-}$ shows up three times. The first time is of the non-emptiness of $\mathcal{S}_{r+2}([\omega^{n-1}_{0}]_{\text{BC}},\mu)$ according to \cite{Geo25}. And the second time is the smoothness of $\mathcal{S}_{r+2}([\omega^{n-1}_{0}]_{\text{BC}},\mu)$, i.e., 
\[
i\partial\overline{\partial}\omega^{n-2}_{-}\wedge\omega_{\varphi_{0}}\leqslant 0,
\]
so that the maximum principle can be used to prove the surjectivity of $L_{\varphi_{0}}$ for $\varphi_{0}\in\mathcal{S}_{r+2}([\omega^{n-1}_{0}]_{\text{BC}},\mu)$. 
This inequality also implies that 
\[
0\in\widehat{\Xi}_{1}(\omega_{\varphi_{0}}):=\{\widehat{\operatorname{sgn}}_{1}(\omega_{\varphi_{0}},\omega)\mid \text{$\omega$ is a Hermitian metric on $X$ of class $C^{r-2,\alpha}$}\}.
\]
In the third time, we need the fact that
\[
0\text{ or }-1\in\widehat{\Xi}_{1}(\omega_{\varphi_{0}}),
\]
to derive the non-existence of non-K\"ahler extremal form-type Calabi-Yau metric. However, if $X$ admits no such $\omega_{-}$, we are not sure whether the non-emptiness and smoothness of $\mathcal{S}_{r+2}([\omega^{n-1}_{0}]_{\text{BC}},\mu)$ still holds or not. And in consideration of this, we raise the following question.

\begin{question}\label{ques-sol-form-type--1}
	Assume that $(X,\omega_{0})$ is an $n$-dimensional compact balanced manifold. If 
	\[
	0(\text{or }-1)\in\widehat{\Xi}_{1}(\omega_{\varphi_{0}}),
	\]
	for some $\varphi_{0}\in \mathcal{P}_{r+2}([\omega^{n-1}_{0}]_{\text{BC}})$, determine whether the solution space $\mathcal{S}_{r+2}([\omega^{n-1}_{0}]_{\text{BC}},\mu)$ of the form-type Calabi-Yau equation (\ref{eq-ft-CY}) is always non-empty and smooth or not.
\end{question}

And we are also curious about the following questions.

\begin{question}\label{ques-det-Xi_1(omega-phi)}
	Assume that $(X,\omega_{0})$ is an $n$-dimensional compact balanced manifold.
	\begin{itemize}
		\item [(1)] Determine $\widehat{\Xi}_{1}(\omega_{\varphi})$ for each balanced metric $\omega_{\varphi}$ with respect to $\varphi\in\mathcal{P}_{r+2}([\omega^{n-1}_{0}]_{\text{BC}})$.
		\item [(2)] Determine the existence of $\varphi\in\mathcal{P}_{r+2}([\omega^{n-1}_{0}]_{\text{BC}})$ such that 
		\[
		\widehat{\Xi}_{1}(\omega_{\varphi})=\{1\}.
		\]
		\item [(3)] Determine the existence of $\varphi\in \mathcal{P}_{r+2}([\omega^{n-1}_{0}]_{\text{BC}})$, so that $\omega_{\varphi}$ is not K\"ahler and that the Euler-Lagrange equation (\ref{eq-crit-extr-metr-eq}) with respect to $\omega_{\varphi}$ has a weak solution in $D'^{0,0}(X)$.
	\end{itemize}
\end{question}

The study of $\operatorname{sgn}_{k}(\omega)$ can be interesting. For example, Pujia and Ugarte found that one of the constants that determine the solution of the anomaly flow with respect to $\omega$ is dependent on $\operatorname{sgn}_{1}(\omega)$ in \cite{PU21}.

As every balanced metric in $\mathcal{P}_{r+2}([\omega^{n-1}_{0}]_{\text{BC}})$ satisfies a form-type Calabi-Yau equation with respect to a certain positive $\mu\in C^{r,\alpha}(X,\Lambda^{n,n}_{\mathbb{R}})$, the assumptions in Question \ref{ques-det-Xi_1(omega-phi)} is not too weak. The motivation of Question \ref{ques-det-Xi_1(omega-phi)} is the search of non-K\"ahler extremal form-type Calabi-Yau metrics. And if the answer to Question \ref{ques-form-type-for-hermitian} is positive, we can consider the Euler-Lagrange equation (\ref{eq-crit-extr-metr-eq}) with respect to an arbitrary smooth Hermitian metric $\omega$ independently. And the restriction to an $\omega_{\varphi}$ where $\varphi\in\mathcal{S}_{r+2}([\omega^{n-1}_{0}]_{\text{BC}},\mu)$ for a particular $\omega_{0}$ or the choice of positive $\mu\in C^{\infty}(X,\Lambda^{n,n}_{\mathbb{R}})$ can be cancelled.

Besides, we also ask the following question.
\begin{question}\label{ques-det-Xi-k}
	Assume that $(X,\omega_{0})$ is an $n$-dimensional compact Hermitian manifold. Let us fix $m\in[1,n-1]\cap \mathbb{Z}$. Determine $\widehat{\Xi}_{m}(\omega)$ for Hermitian metrics $\omega$ of class $C^{r,\alpha}$. 
\end{question}

As a result of Theorem \ref{thm-smoothness-of-S} we have established the smoothness of $\mathcal{S}_{r+2}([\omega^{n-1}_{0}]_{\text{BC}},\mu)$ and $\overline{\mathcal{S}}_{r}([\omega^{n-1}_{0}]_{\text{BC}},\mu)$. And by virtue of Theorem \ref{thm-p-is-fiber-bundle}, the differentiable structures of $\mathcal{S}_{r+2}([\omega^{n-1}_{0}]_{\text{BC}},\mu)$ and $\overline{\mathcal{S}}_{r}([\omega^{n-1}_{0}]_{\text{BC}},\mu)$ vary with respect to $[\omega^{n-1}_{0}]_{\text{BC}}\in\mathcal{B}(X)$ when $X$ admits a smooth Hermitian metric $\omega_{-}$ such that
\[
i\partial\overline{\partial}\omega^{n-2}_{-}\leqslant 0.
\]
Thus we may define metrics and connections and discuss some smooth functionals over them. In particular, the variation of the structures of $\mathcal{S}_{r+2}([\omega^{n-1}_{0}]_{\text{BC}},\mu)$ with respect to $[\omega^{n-1}_{0}]_{\text{BC}}$ may be interesting. We note that the invariance of the differential structures of $\mathcal{S}_{r+2}([\omega^{n-1}_{0}]_{\text{BC}},\mu)$ is true if the Palais-Smale-like condition of $p$ is satisfied( As for the Palais-Smale condition, we refer to \cite{Chang93}). And these discussions may be helpful to the search of canonical metrics. This strategy is common in the theory of extremal K\"ahler metrics, for example, we refer the readers to the monograph \cite{Sz14} of Sz\'ekelyhidi.

Moreover, we can derive the following fact from Theorem \ref{thm-intr-smoothness-S}, Corollary \ref{cor-intro-S-C1-frechet-and-contractible} and Theorem \ref{thm-intr-main-thm}. We denote 
\[
\begin{aligned}
	&M([\omega^{n-1}_{0}]_{\text{BC}},\mu):=\sup_{\varphi\in\mathcal{S}_{r+2}([\omega^{n-1}_{0}]_{\text{BC}},\mu)}{C(\varphi)} \quad \text{and}\\
	&m([\omega^{n-1}_{0}]_{\text{BC}},\mu):=\inf_{\varphi\in\mathcal{S}_{r+2}([\omega^{n-1}_{0}]_{\text{BC}},\mu)}{C(\varphi)}
\end{aligned}
\]
following the notation in the first part of the series below.

\begin{corollary}\label{cor-part-answer-to-FWW10}
	Assume that $(X,\omega_{0})$ is an $n$-dimensional ($n\geqslant 3$) non-K\"ahler compact balanced manifold which admits a smooth sub-astheno-K\"ahler metric. Let $\mu$ be a fixed smooth volume form on $X$ which is normalized so that 
	\[
	\int_{X}{\mu}=1.
	\]
	Then  
	\[
	\{C(\varphi)\mid \varphi\in \mathcal{S}_{r+2}([\omega^{n-1}_{0}]_{\text{BC}},\mu)\}=(m([\omega^{n-1}_{0}]_{\text{BC}},\mu), M([\omega^{n-1}_{0}]_{\text{BC}},\mu)),
	\]
	for $k\in\mathbb{N}\cap[n+6,+\infty]$ and $\alpha\in(0,1)$. In particular, if $X$ admits a smooth astheno-K\"ahler metric, we have 
	\[
	m([\omega^{n-1}_{0}]_{\text{BC}},\mu)=0.
	\]
\end{corollary}

\begin{proof}
	By the continuity of $C(\varphi)$ with respect to $\varphi\in\mathcal{S}_{r+2}([\omega^{n-1}_{0}]_{\text{BC}},\mu)$, and the contractibility of $\mathcal{S}_{r+2}([\omega^{n-1}_{0}]_{\text{BC}},\mu)$, we see that every $c\in(m([\omega^{n-1}_{0}]_{\text{BC}},\mu),M([\omega^{n-1}_{0}]_{\text{BC}},\mu))$ can be realized by a twisted constant $C(\varphi)$ when $r\geqslant n+6$. If $X$ admits a smooth astheno-K\"ahler metric $\omega_{a}$, we obtain 
	\[
	m([\omega^{n-1}_{0}]_{\text{BC}},\mu)=0
	\]
	in a similar fashion to that in the first part of the series with the help of the new correction operators $R_{a}$ introduced in Definition \ref{def-correction-operator-Ra-R-}. As we moreover assume that $r\geqslant n+6$, we see that neither of $M([\omega^{n-1}_{0}]_{\text{BC}},\mu)$ and $m([\omega^{n-1}_{0}]_{\text{BC}},\mu)$ can be attained by Theorem \ref{thm-intr-main-thm} and the non-K\"ahler assumption we imposed upon $X$. The proof is thus complete.  
\end{proof}

Corollary \ref{cor-part-answer-to-FWW10} gives a definite answer to a question raised by Fu, Wang and Wu in \cite{FWW10} in the case of a compact balanced manifold which admits a smooth sub-astheno-K\"ahler metric. We recall that in the discussion of the form-type Calabi-Yau equation on a complex torus, Fu, Wang and Wu divided their theorem into the uniqueness part \cite[Theorem 1(1)]{FWW10} and the existence part \cite[Theorem 1(2)]{FWW10}. And the uniqueness part of the form-type Calabi-Yau equation was generalized to the case in which $X$ is an arbitrary compact K\"ahler manifold( Theorem \ref{thm-FWW10}). However, the existence part of the case in which $X$ is a compact K\"ahler manifold is still an open problem that time.

In view of the results in the K\"ahler case, we pose the following question. 

\begin{question}\label{ques-M-independence-of-mu-in-general}
	Assume that $(X,\omega_{0})$ is an $n$-dimensional ($n\geqslant 3$) non-K\"ahler compact balanced manifold which admits a smooth sub-astheno-K\"ahler metric. Then are the supremums of the twisted constants $M([\omega^{n-1}_{0}]_{\text{BC}},\mu)$ independent of the choices of the normalized smooth volume form $\mu$ on $X$?
\end{question}

Following the discussion of this paper, it seems that if $X$ is a compact balanced manifold which admits a smooth sub-astheno-K\"ahler metric $\omega_{-}$ in our setting, the discussion of critical points of the functional 
\[
\begin{aligned}
	\overline{F}|_{\overline{\mathcal{S}}_{r}([\omega^{n-1}_{0}]_{\text{BC}},\mu)}:\overline{\mathcal{S}}_{r}([\omega^{n-1}_{0}]_{\text{BC}},\mu)&\longrightarrow \mathbb{R}\\
	\Theta&\mapsto \int_{X}{\omega^{n}_{\Theta}}
\end{aligned}
\]
cannot provide us with new types of canonical Hermitian metrics by Theorem \ref{thm-main-thm}. Thus we ask the following question.
\begin{question}\label{ques-good-functional}
	Assume that $(X^{n},\omega_{0})$ ($n\geqslant 3$) is a compact balanced manifold which admits a smooth sub-astheno-K\"ahler metric $\omega_{-}$, i.e.,  
	\[
	i\partial\overline{\partial}\omega^{n-2}_{-}\leqslant 0.
	\]
	Determine a natural functional over $\mathcal{S}_{r+2}([\omega^{n-1}_{0}]_{\text{BC}},\mu)$ or $\overline{\mathcal{S}}_{r}([\omega^{n-1}_{0}]_{\text{BC}},\mu)$ which produces canonical non-K\"ahler metrics by its critical points.
\end{question}

To end this paper, we mention that Theorem \ref{thm-p-is-fiber-bundle} contains little information on the variance of its fibers. So we ask the following problem.
\begin{problem}\label{prblm-degen-of-fiber-bundle}
	Under the setting in Section \ref{Sect-setting}, we assume that $r\in\mathbb{Z}\cap[n+6,+\infty)$. Determine a meaningful extension of the split submersion $\mathcal{S}^{tot}_{r+2}(X,\mu)$ over $\mathcal{B}(X)$ to a split submersion over the nef and big cone of $(n-1,n-1)$-classes on $X$. And describe its degeneration at $\xi\in\partial\mathcal{B}(X)\cap \mathcal{E}(X)^{\circ}$. Here 
	\[
	\mathcal{E}(X)=\{[\Theta]_{\text{BC}}\in H^{n-1,n-1}_{\text{BC}}(X,\mathbb{R})\mid \text{$\Theta$ is a $d$-closed positive $(n-1,n-1)$-current on $X$}\}
	\]
	is the pseudo-effective cone of $(n-1,n-1)$-classes on $X$. Moreover, determine whether $p:\mathcal{S}^{tot}_{r+2}(X,\mu)\rightarrow \mathcal{B}(X)$ is a fiber bundle.
\end{problem}

\section{Acknowledgements}

This is a rough draft of our recent works. Thus it contains many typos. Therefore, we leave the formal acknowledgement in the next version. We post it here as a piece of evidence for mid-term assessment of our recent study.

\end{document}